\documentclass[11pt]{article}
\usepackage{amsmath,amssymb,latexsym,epsf,mathabx,color}
\usepackage{graphicx}
\usepackage{bbm}
\usepackage{amsmath,amssymb,amsthm}
\usepackage{graphicx}
\usepackage{geometry}
\usepackage[all]{xy}
\begin{document}
\newcommand{\heartv}{\bullet}
\newcommand{\truncv}{\odot}
\newcommand{\zerov}{\circ}
\newtheorem{Th}{Theorem}[section]
\newtheorem{Def}[Th]{Definition}
\newtheorem{Lem}[Th]{Lemma}
\newtheorem{Pro}[Th]{Proposition}
\newtheorem{Cor}[Th]{Corollary}
\newtheorem{Rem}[Th]{Remark}
\newtheorem{Exm}[Th]{Example}
\newtheorem{Sc}[Th]{}
\def\Pf#1{{\noindent\bf Proof}.\setcounter{equation}{0}}
\def\bg#1{\begin{#1}\setcounter{equation}{0}}
\def\ed#1{\end{#1}\setcounter{equation}{0}}


\title{\bf  Tensor ideal approximation theory in tensor extriangulated categories }

\smallskip
\author{ Yilong Zheng, Peiyu Zhang and YingYing Guo\\ 
}
\date{}
\maketitle
%
%
%
\begin{abstract}
\vskip 10pt%
In this paper, we develop tensor ideal approximation theory in tensor extriangulated categories. We introduce tensor ideals of morphisms and investigate their basic properties,
and establish that precovers and special precovers are preserved under tensoring with arbitrary objects.
Furthermore, we introduce complete tensor ideal cotorsion pairs and prove that Salce's Lemma and Christensen's Lemma hold in a tensor extriangulated category.
\vskip 10pt




\end{abstract}
%
\vskip 30pt

\section{Introduction}
Approximation theory is an important topic in homological algebra and representation theory. In classical approximation theory, one usually approximates objects by objects belonging to a prescribed subcategory; see, for example, Auslander and Smal{\o} \cite{AS}. Fu, Guil Asensio, Herzog and Torrecillas \cite{FGHT} introduced ideal approximation theory, in which ideals of morphisms replace subcategories as approximating classes. Morphism ideals and related structures also arise naturally in triangulated categories. Christensen \cite{C} studied ideals together
with phantom and ghost morphisms, while Beligiannis \cite{B} developed relative homological algebra in triangulated categories. In the extriangulated setting, Zhao and Huang \cite{ZH} investigated phantom ideals and ideal cotorsion pairs, and Xu, Fu, Gao and Sun \cite{XFGS} systematically developed ideal approximation theory and established extriangulated versions of several fundamental results.

Let $(\mathcal C,\mathbb E,\mathfrak s)$ be an extriangulated category \cite{NP} and let $\mathcal I$ be an ideal of $\mathcal C$. Recall that two morphisms $i:A\longrightarrow B,\,\,j:X\longrightarrow Y$
are said to be $\mathbb E$-orthogonal if $i^{*}j_{*}\delta=0$ for every $\delta\in\mathbb E(B,X)$. This notion gives rise to the left and right orthogonal ideals of a given ideal. An $\mathbb E$-orthogonal pair $(\mathcal I,\mathcal J)$ is called an ideal cotorsion pair if $\mathcal I={}^{\perp_{\mathbb E}}\mathcal J,\,\,\mathcal J=\mathcal I^{\perp_{\mathbb E}}.$
Moreover, a morphism $i:I\to C$ in $\mathcal I$ is called a special $\mathcal I$-precover if it occurs in an appropriate $\mathbb E$-triangle whose corresponding left-hand morphism belongs to the associated orthogonal ideal. The notions of special preenvelopes and special preenveloping ideals are defined dually. Cotorsion pairs are important tools in relative homological algebra and are closely related to model structures; see, for example, Hovey \cite{H1}.

Extriangulated categories were introduced by Nakaoka and Palu \cite{NP} as a simultaneous generalization of exact categories and triangulated categories. On the other hand, tensor structures play an important role in algebra, geometry, topology and representation theory. For instance, Balmer \cite{B1} developed the spectrum of tensor triangulated categories
by means of prime tensor ideals. We point out that tensor ideals in tensor triangular geometry are usually thick tensor ideals of objects, whereas the tensor ideals considered here are ideals of morphisms. Recently, Bennett-Tennenhaus, Goodbody, Letz and Shah \cite{BGLS} introduced tensor extriangulated categories by equipping an extriangulated category with a compatible symmetric monoidal structure. It is therefore natural to ask whether ideal approximation theory can be developed in a way compatible with the tensor structure, and how orthogonal ideals, special precovers, cotorsion pairs and phantom ideals behave under tensor products. However, the ideal-theoretic properties established in the extriangulated setting do not, in general, imply compatibility with tensor products. This motivates the study of morphism ideals that are stable under tensoring, as well as the behavior of orthogonal ideals and special approximations under tensor products.


In this paper, we develop ideal approximation theory for tensor ideals in tensor extriangulated categories. We first establish several basic properties of tensor ideals, including their closure under natural operations and, under suitable assumptions, under $\mathbb E$-orthogonality. We also show that precovers and special precovers are preserved by tensoring. We then introduce complete tensor ideal cotorsion pairs and prove that they are closed under the Christensen operations.

The paper is organized as follows. In Section 2, we recall some basic notions concerning ideals and tensor extriangulated categories,
and introduce the definition of tensor ideals and their basic properties,
and mainly establish that precovers and special precovers are preserved under tensoring with arbitrary objects.
In Section 3, we introduce complete tensor ideal cotorsion pairs and prove that Salce's Lemma and Christensen's Lemma hold in a tensor extriangulated category.
\hskip 18pt

\section{Preliminaries}
In this section, we introduce the notion of a tensor ideal in tensor extriangulated categories and investigate their basic properties.
For example, we show that tensor ideals are closed under sums, intersections, products, and extensions. In a closed tensor extriangulated category in which every object is strongly dualisable,
we prove that the left and right $\mathbb E$-orthogonal ideals of a tensor ideal are again tensor ideals.
Finally, we mainly show that precovers and special precovers are preserved under tensoring with arbitrary objects.

Firstly, we briefly recall the notions of ideals and tensor extriangulated categories, and introduce the definition of a tensor ideal.  We shall omit the definitions and basic properties of extriangulated categories here, and refer the reader to \cite{NP} for details.

\subsection{Ideals}
Let $\mathcal C$ be an additive category. Recall that an ideal $\mathcal I$ of $\mathcal C$ is an additive subbifunctor of $\operatorname{Hom}_{\mathcal C}(-,-):\mathcal C^{op}\times\mathcal C\longrightarrow\operatorname{Ab}.$ Equivalently, for every pair of objects $A,B\in\mathcal C$, one has an abelian subgroup $\mathcal I(A,B)\subseteq\mathrm{Hom}_{\mathcal{C}}(A,B),$ which is stable under composition from both sides. More precisely, whenever $i:A\longrightarrow B$ belongs to $\mathcal I$, and $f:X\longrightarrow A,\,\,g:B\longrightarrow Y$ are arbitrary morphisms in $\mathcal C$, we have $gif\in\mathcal I(X,Y).$ Moreover, we call the ideal $\mathcal I$ is closed under pre-composition if $gi\in\mathcal I$. Dually, we call $\mathcal I$ is closed under post-composition if $if\in\mathcal I$. We let $\mathrm{Hom}_\mathcal{C}$ denote the largest ideal consisting of all morphisms in $\mathcal{C}$. In the rest of the paper, unless otherwise specified, $\mathcal{C}(-,-)=\mathrm{Hom}_{\mathcal C}(-,-)$.

For ideal $\mathcal I$, we consider the full subcategory $\operatorname{Ob}(\mathcal I)=\{C\in\mathcal C\mid 1_C\in\mathcal I(C,C)\}.$ Then $\operatorname{Ob}(\mathcal I)$ is an additive subcategory of $\mathcal C$ by \cite[Section 2.4]{XFGS}. Moreover, if $\mathcal I_1$ and $\mathcal I_2$ are ideals of $\mathcal C$, then both $\mathcal I_1\cap\mathcal I_2\,\,\text{and}\,\,\mathcal I_1+\mathcal I_2$ are also ideals of $\mathcal C$.

Let $\mathcal{M}$ be a class of morphisms in $\mathcal{C}$, and $\text{Mor}\,\mathcal{C}$ is the collection of all morphisms in $\mathcal{C}$. Throughout this paper, we denote the following by \cite[Section 3.1]{ZH}:
$$
\begin{aligned}
&\mathcal M^{\perp_{\mathbb E}}:=\{\,g\in\operatorname{Mor}\mathcal C\mid m^{*}g_{*}\delta=0\text{ for any }m\in\mathcal M\text{ and any }\mathbb E\text{-extension }\delta\,\};\\
&{}^{\perp_{\mathbb E}}\mathcal M:=\{\,g\in\operatorname{Mor}\mathcal C\mid g^{*}m_{*}\delta=0\text{ for any }m\in\mathcal M\text{ and any }\mathbb E\text{-extension }\delta\,\};\\
\end{aligned}
$$
Then $\mathcal M^{\perp_{\mathbb E}}$ and ${}^{\perp_{\mathbb E}}\mathcal M$ are ideals of $\mathcal{C}$ \cite{ZH}.

\begin{Def}\text{\rm\cite[Definition 3.4]{ZH}}
$(1)$ Let $f\in\mathcal C(X,C)$ and $g\in\mathcal C(A,Y)$. The pair $(f,g)$ is said to be $\mathbb E$-orthogonal if $f^{*}g_{*}\delta=0$ (or equivalently, $g_{*}f^{*}\delta=0$) for any $\delta\in\mathbb E(C,A)$.

$(2)$ Let $\mathcal I$ and $\mathcal J$ be ideals of $\mathcal C$. The pair $(\mathcal I,\mathcal J)$ is said to be $\mathbb E$-orthogonal if the pair $(i,j)$ is $\mathbb E$-orthogonal for any $i\in\mathcal I$ and $j\in\mathcal J$.
\end{Def}

\begin{Def}\text{\rm\cite[Definition 3.8]{ZH}}
An $\mathbb E$-orthogonal pair $(\mathcal I,\mathcal J)$ of ideals of $\mathcal C$ is called an $\mathbb E$-cotorsion pair if $\mathcal I={}^{\perp_{\mathbb E}}\mathcal J\,\,\text{and}\,\,\mathcal J=\mathcal I^{\perp_{\mathbb E}}.$
\end{Def}

\begin{Def}\text{\rm\cite[Definition 3.6]{ZH}}
Let $\mathcal I$ be an ideal of $\mathcal C$ and $C\in\mathcal C$.

$(1)$ An \textbf{$\mathcal I$-precover} of $C$ is a morphism $i:X\longrightarrow C$ in $\mathcal I$ such that any morphism $i':X'\longrightarrow C$ in $\mathcal I$ factors through $i$, that is, there exists a morphism $g:X'\longrightarrow X$ such that $i'=ig$.
$$
\xymatrix{& X'\ar@{-->}[dl]_{g}\ar[d]^{i'} &\\
X\ar[r]_{i} & C.
}
$$
$(2)$ Let $(\mathcal C,\mathbb E,\mathfrak s)$ be a triple satisfying $(\mathrm{ET}1)$ and $(\mathrm{ET}2)$. A morphism $i:X\longrightarrow C$ in $\mathcal I$ is called a \textbf{special $\mathcal I$-precover} of $C$ if there exists a morphism of $\mathbb E$-triangles
$$
\xymatrix{
A\ar[r]\ar[d]_{j}&B\ar[r]\ar[d]&C\ar@{-->}[r]^{\delta}\ar@{=}[d]&{}\\
A'\ar[r]&X\ar[r]^{i}&C\ar@{-->}[r]^{\delta'}&{}
}
$$
with $j\in\mathcal I^{\perp_{\mathbb E}}$.

$(3)$ A morphism $i\colon X\longrightarrow C$ in $\mathcal{I}$ is called an
\emph{object-special $\mathcal{I}$-precover} \cite[Definition 5.1]{ZH}
of $C$ if there exists an $\mathbb{E}$-triangle
$$
\xymatrix{
A \ar[r] & X \ar[r]^{i} & C \ar@{-->}[r]^{\delta} & {}
}
$$
with $A\in\mathcal{I}^{\perp_{\mathbb{E}}}$.
\end{Def}

An ideal $\mathcal I$ of $\mathcal C$ is called a (special) precovering ideal of $\mathcal C$ if any object in $\mathcal C$ admits an (a special) $\mathcal I$-precover.
Dually, the notions of a (special) $\mathcal I$-preenvelope of an object and a (special) preenveloping ideal are defined. An ideal cotorsion pair $(\mathcal{I},\mathcal{J})$ is \textbf{complete} if $\mathcal{I}$ is special precovering and $\mathcal{J}$ is special preenveloping.

\subsection{Tensor ideals}
Recall that a monoidal category $(\mathcal{C},\otimes,\mathbbm{1})$ consists of a category $\mathcal{C}$, a functor
$$
\otimes:\mathcal{C}\times\mathcal{C}\longrightarrow\mathcal{C},
$$
called the \emph{tensor product}, and a \emph{unit} object $\mathbbm{1}\in\mathcal{C}$, together with natural isomorphisms
$$
\alpha_{X,Y,Z}:X\otimes(Y\otimes Z)\xrightarrow{\ \cong\ }(X\otimes Y)\otimes Z,
$$
and
$$
\lambda_X:\mathbbm{1}\otimes X\xrightarrow{\ \cong\ }X,
\qquad
\rho_X:X\otimes\mathbbm{1}\xrightarrow{\ \cong\ }X,
$$
satisfying the usual coherence axioms. It is called \emph{symmetric} if there is a natural isomorphism
$$
\sigma_{X,Y}:X\otimes Y\xrightarrow{\ \cong\ }Y\otimes X
$$
satisfying the corresponding coherence axioms. For a detailed definition see \cite[XI.1]{L} and see \cite{K} for a minimal set of coherence axioms.

\begin{Def}\text{\rm\cite[Definition 4.3]{BGLS}}
We call a tuple $(\mathcal{C},\mathbb{E},\mathfrak{s},\otimes,\mathbbm{1})$ a
\emph{monoidal extriangulated category} if:

$(1)$ $(\mathcal{C},\otimes,\mathbbm{1})$ is a monoidal category;

$(2)$ $(\mathcal{C},\mathbb{E},\mathfrak{s})$ is an extriangulated category;

$(3)$ $\otimes=(-\otimes-,\varphi,\psi):(\mathcal{C},\mathbb{E},\mathfrak{s})\times(\mathcal{C},\mathbb{E},\mathfrak{s})\longrightarrow(\mathcal{C},\mathbb{E},\mathfrak{s})$ is a biextriangulated functor; and

$(4)$ the natural isomorphisms $\alpha,\lambda,\rho$ from the monoidal structure are extriangulated natural transformations in each variable.
\end{Def}
We say a monoidal extriangulated category $(\mathcal{C},\mathbb{E},\mathfrak{s},\otimes,\mathbbm{1})$ is \emph{strong}, if the biextriangulated functor $(-\otimes-,\varphi,\psi)$ is strong (see \cite[Definition 3.17]{BGLS}).

A \textbf{tensor extriangulated category} is a monoidal extriangulated category where the monoidal structure is symmetric and the corresponding natural transformation $\sigma$ is extriangulated in each variable.

A symmetric monoidal category $(\mathcal{C},\otimes,\mathbbm{1})$ is closed\cite{BGLS} if there is an internal $\mathrm{hom}$
$$
\operatorname{hom}(-,-):\mathcal{C}^{\mathrm{op}}\times\mathcal{C}\longrightarrow\mathcal{C},
$$
meaning a bifunctor such that, for every $X\in\mathcal{C}$, the functor $\operatorname{hom}(X,-)$ is right adjoint to $-\otimes X$.

\begin{Def}\text{\rm\cite[Definition 4.9]{BGLS}}
We say that a tensor extriangulated category $(\mathcal{C},\mathbb{E},\mathfrak{s},\otimes,\mathbbm{1})$ is closed if there is a biextriangulated functor
$\operatorname{hom}(-,-):\mathcal{C}^{\mathrm{op}}\times\mathcal{C}\longrightarrow\mathcal{C}$ such that, for any $X\in\mathcal{C}$, the functor $\operatorname{hom}(X,-)$ is an extriangulated right adjoint to $-\otimes X$.
\end{Def}
Moreover, since the adjoint pair is extriangulated, we have $\mathbb{E}(A\otimes X,B)\cong\mathbb{E}(A,\operatorname{hom}(X,B))$ for any objects $A,B\in\mathcal{C}$ by \text{\rm\cite[Lemma 3.8]{BGLS}}.

Let $(\mathcal{C},\otimes,\mathbbm{1})$ be a closed monoidal category. The dualisation functor in \cite[Section 5.8]{BGLS} is given by
$$
(-)^{\vee}:=\operatorname{hom}(-,\mathbbm{1})\colon\mathcal{C}^{\mathrm{op}}\longrightarrow\mathcal{C}.
$$
An object $X$ in $\mathcal{C}$ is called strongly dualisable, if the natural transformation $X^{\vee}\otimes Y\longrightarrow\operatorname{hom}(X,Y)$ is an isomorphism. When the monoidal product is symmetric, then there exists a natural
transformation $X \longrightarrow (X^\vee)^\vee.$ This is an isomorphism if $X$ is strongly dualisable. Note that if $(\mathcal C,\mathbb E,\mathfrak s,\otimes,\mathbbm{1})$ is closed tensor extriangulated and if $X$ is strongly dualisable,
then the natural isomorphisms $X^\vee\otimes - \longrightarrow \operatorname{hom}(X,-)$ and $X\otimes - \longrightarrow (X^\vee)^\vee\otimes -$ are compositions of extriangulated natural transformations, and hence extriangulated.

Let $f:A\to B$ and $g:C\to D$ be two morphisms in $\mathcal C$. By the bifunctoriality of the tensor product, we have the following commutative diagram:
$$
\xymatrix{
A\otimes C\ar@{-->}[dr]^{f\otimes g}\ar[r]^{f\otimes 1_C}\ar[d]_{1_A\otimes g}&B\otimes C\ar[d]^{1_B\otimes g}\\
A\otimes D\ar[r]_{f\otimes 1_D}&B\otimes D.
}
$$
Thus, the tensor product of $f$ and $g$ is the morphism $f\otimes g:A\otimes C\longrightarrow B\otimes D$ given by $f\otimes g=(1_B\otimes g)\circ(f\otimes 1_C)=(f\otimes 1_D)\circ(1_A\otimes g).$

Motivated by \cite[Definition 2.5]{M}, we give the concept of tensor ideal.

\begin{Def}\label{1}
Let $(\mathcal C,\otimes,\mathbbm{1})$ be a tensor extriangulated category, and let $\mathcal I$ be an ideal of $\mathcal C$. We call $\mathcal I$ a tensor ideal if for any objects $A,B,T\in\mathcal C$ and any morphism $f\colon A\longrightarrow B$ with $f\in\mathcal I(A,B)$, one has $f\otimes 1_T\in\mathcal I.$
\end{Def}

\begin{Rem}
Let $\mathcal X$ be a full subcategory of $\mathcal C$, which is also a tensor ideal of objects, see \cite[Section 6.1]{BGLS}. Let
$$
\mathcal I(\mathcal X)=\left\{f\, \middle|\,f \text{ factors through some object } X\in\mathcal X\right\},
$$
and it is not difficult to verify that $\mathcal I(\mathcal X)$ is a smallest ideal containing $\mathcal X$. Let $f\colon A\longrightarrow B$ factor through some $X\in\mathcal X$. Choose $A\xrightarrow{\,a\,}X\xrightarrow{\,b\,}B$ and $f=ba.$ For every object $T\in\mathcal C$, the bifunctoriality of the tensor product gives $f\otimes1_T=(b\otimes1_T)\circ(a\otimes1_T).$ Hence $f\otimes1_T$ factors through $X\otimes T$. Since $\mathcal X$ is a tensor ideal of objects, we have $X\otimes T\in\mathcal X.$ Therefore $f\otimes1_T\in\mathcal I(\mathcal X)(A\otimes T,B\otimes T).$ Thus $\mathcal I(\mathcal X)$ is a tensor ideal of $\mathcal C$.
\end{Rem}

An ideal is required to be closed under composition with morphisms on both the left and the right.
However, a tensor ideal does not seem to satisfy this property by definition. The following result nevertheless shows that the two condition are in fact equivalent.

\begin{Lem}\label{L3}
Let $(\mathcal C,\otimes,\mathbbm{1})$ be a tensor extriangulated category and $\mathcal I$ be an ideal. Then the following conditions are equivalent:

$(1)$ For any $f\in\mathcal{I}$ and any object $T\in\mathcal C$, $f\otimes 1_T\in\mathcal I;$

$(2)$ For any $f\in\mathcal{I}$ and any object $T\in\mathcal C$, $1_T\otimes f\in\mathcal I;$

$(3)$ For any $f\in\mathcal{I}$ and any morphism $g\in\mathcal C$, $f\otimes g\in\mathcal I;$

$(4)$ For any $f\in\mathcal{I}$ and any morphism $g\in\mathcal C$, $g\otimes f\in\mathcal I.$
\end{Lem}

\Pf. Clearly, $(3)\Rightarrow(1)$ by taking $g=1_T$.

$(1)\Rightarrow(4)$: Let $f\in\mathcal I(A,B)$ and $g\colon T\to T'$ be any morphism in $\mathcal C$. By the naturality of the symmetry constraint of $(\mathcal C,\otimes,\mathbbm{1})$ and $(1)$, we have $1_T\otimes f\in\mathcal I(T\otimes A,T\otimes B).$ Consider the following commutative diagram:
$$
\xymatrix{
T\otimes A\ar[r]^{1_T\otimes f}\ar[d]_{g\otimes 1_A}\ar@{-->}[dr]^{g\otimes f}&T\otimes B\ar[d]^{g\otimes 1_B}\\
T'\otimes A\ar[r]_{1_{T'}\otimes f}&T'\otimes B
},
$$
we obtain $g\otimes f=(g\otimes 1_B)\circ(1_T\otimes f)$. Since $\mathcal I$ is an ideal, it follows that $g\otimes f\in\mathcal I.$

$(4)\Rightarrow(2)$: Let $f\in\mathcal I(A,B)$ and $g\colon T\to T'$ be any morphism in $\mathcal C$, then $g\otimes f\in\mathcal{I}(T\otimes A,T'\otimes B)$. By the naturality of the symmetry constraint, together with $\sigma_{T,A}^{-1}=\sigma_{A,T}$, we have $f\otimes g=\sigma_{T',B}\circ(g\otimes f)\circ \sigma_{A,T}$ by the following commutative diagram:
$$
\xymatrix{
T\otimes A\ar[r]^{g\otimes f}\ar[d]_{\sigma_{T,A}}&T'\otimes B\ar[d]^{\sigma_{T',B}}\\
A\otimes T\ar[r]_{f\otimes g}&B\otimes T'.
}
$$
Since $\mathcal I$ is an ideal, it follows that $f\otimes g\in\mathcal I.$

$(2)\Rightarrow(3)$: Let $f\in\mathcal I(A,B)$ and $g:T\to T'$ be any morphism in $\mathcal C$. By the naturality of the symmetry constraint of $(\mathcal C,\otimes,\mathbbm{1})$ and (2), we have $f\otimes 1_T=\sigma_{T,B}\circ(1_T\otimes f)\circ\sigma_{A,T}\in\mathcal I.$ Consider the following commutative diagram:
$$
\xymatrix{
A\otimes T\ar[r]^{f\otimes 1_T}\ar[d]_{1_A\otimes g}\ar[dr]^{f\otimes g}&B\otimes T\ar[d]^{1_B\otimes g}\\
A\otimes T'\ar[r]_{f\otimes 1_{T'}}&B\otimes T'.
}
$$
We obtain $f\otimes g=(1_B\otimes g)\circ(f\otimes 1_T).$ Since $\mathcal I$ is an ideal, it follows that $f\otimes g\in\mathcal I$.
\ \hfill $\Box$
\vskip 10pt

\begin{Cor}
Let $(\mathcal C,\otimes,\mathbbm{1})$ be a tensor extriangulated category and $\mathcal I$ be an ideal. Let $f_j\colon A_j\longrightarrow B_j$ be morphisms in $\mathcal C$, where $1\leq j\leq n$. If $f_i\in\mathcal I$ for some $1\leq i\leq n$, then $f_1\otimes\cdots\otimes f_n\in\mathcal I.$ More precisely, $f_1\otimes\cdots\otimes f_n\in\mathcal I\left(A_1\otimes\cdots\otimes A_n,\,B_1\otimes\cdots\otimes B_n\right).$
\end{Cor}

We now introduce a lemma frequently used in this paper. For the definition of homotopy cartesian in extriangulated category, we refer to \cite[Definition 3.1]{H}.

\begin{Lem}
Let $(\mathcal C,\otimes,\mathbbm{1})$ be a tensor extriangulated category. Suppose that the commutative square
$$
\xymatrix{
A \ar[r]^{x} \ar[d]_{a}&B \ar[d]^{b}\\
A' \ar[r]_{x'}&B'
}
$$
is homotopy cartesian. Then, for every object $T\in\mathcal C$, the commutative square
$$
\xymatrix{
A\otimes T\ar[r]^{x\otimes1_T}\ar[d]_{a\otimes1_T}&B\otimes T\ar[d]^{b\otimes1_T}\\
A'\otimes T\ar[r]_{x'\otimes1_T}&B'\otimes T
}
$$
is also homotopy cartesian.
\end{Lem}

\Pf.
Since the first square is homotopy cartesian, there exists an $\mathbb E$-triangle
$$
\xymatrix{
A\ar[r]^{\binom{a}{x}\,\,\,\,\,\,\,}&A'\oplus B\ar[r]^{\,\,\,\,\,\,\,(x',-b)}&B'\ar@{-->}[r]^\delta&.
}
$$
By \cite[Definition 4.3(3)]{BGLS}, for any $T\in\mathcal C$, the functor $(-\otimes T,\psi^T)$ is extriangulated. Hence applying $-\otimes T$ to the above $\mathbb E$-triangle yields an $\mathbb E$-triangle
$$
\xymatrix@C=4em{
A\otimes T\ar[r]^{\binom{a}{x}\otimes 1_T\,\,\,\,\,\,\,\,\,\,}&(A'\oplus B)\otimes T\ar[r]^{\,\,\,\,\,\,\,(x',-b)\otimes 1_T}&B'\otimes T\ar@{-->}[r]^{\,\,\,\,\,\,\,\psi^T_{B',A}(\delta)}&{}
}
$$
Since $-\otimes T$ is additive, there is a canonical isomorphism $(A'\oplus B)\otimes T\cong(A'\otimes T)\oplus(B\otimes T).$ Then, the above $\mathbb E$-triangle is isomorphic to
$$
\xymatrix@C=5em{
A\otimes T\ar[r]^{\binom{a\otimes 1_T}{x\otimes 1_T}\,\;\;\;\;\;\;\;\;\;\;\;\,\,}&(A'\otimes T)\oplus(B\otimes T)\ar[r]^{\;\;\;\;\;\;\;\,\,\,\,\,\,\,\,(x'\otimes 1_T,-\,b\otimes 1_T)}&B'\otimes T
\ar@{-->}[r]^{\;\;\;\;\;\;\;\psi^T_{B',A}(\delta)}&{}
}
$$
Therefore, by the definition of a homotopy cartesian square, the second square is homotopy cartesian.
\ \hfill $\Box$
\vskip 10pt

Next, we will give some basic properties of tensor ideals.

\begin{Pro}\label{5}
Let $(\mathcal C,\otimes,\mathbbm{1})$ be a tensor extriangulated category and let $\mathcal I, \mathcal J$ be tensor ideals of $\mathcal C$. Then $\mathcal I+\mathcal J,\,\,\mathcal I\cap\mathcal J\,\,\text{and}\,\,\,\mathcal I\mathcal J$ are tensor ideals of $\mathcal C$.
\end{Pro}

\Pf.
Let $T\in\mathcal C$.

First, let $f\in(\mathcal I+\mathcal J)(A,B)$. Then we write $f=f_1+f_2,$ where $f_1\in\mathcal I(A,B)$ and $f_2\in\mathcal J(A,B)$. Since $\mathcal I$ and $\mathcal J$ are tensor ideals, we have $f_1\otimes1_T\in\mathcal I\,\,\text{and}\,\,f_2\otimes1_T\in\mathcal J.$
Then,
$$
f\otimes1_T=(f_1+f_2)\otimes1_T=(f_1\otimes1_T)+(f_2\otimes1_T)\in\mathcal I+\mathcal J.
$$
Hence $\mathcal I+\mathcal J$ is a tensor ideal of
$\mathcal C$.

Next, let $f\in(\mathcal I\cap\mathcal J)(A,B)$. Then $f\in\mathcal I$ and $f\in\mathcal J$. Therefore $f\otimes1_T\in\mathcal I\,\,\text{and}\,\,f\otimes1_T\in\mathcal J,$ and hence $f\otimes1_T\in\mathcal I\cap\mathcal J.$ Thus $\mathcal I\cap\mathcal J$ is a tensor ideal.

Finally, since $\mathcal I$ and $\mathcal J$ are ideals, $\mathcal I\mathcal J$ is an ideal. For any morphisms $i:I_0\longrightarrow I_1\in\mathcal I,\,\,j:J_0\longrightarrow I_0\in\mathcal J$
and any $T\in\mathcal C$, we have $(ij)\otimes 1_T=(i\otimes 1_T)(j\otimes 1_T).$ Since $\mathcal I$ and $\mathcal J$ are tensor ideals, $i\otimes 1_T\in\mathcal I\,\,\text{and}\,\,j\otimes 1_T\in\mathcal J.$ Thus $(ij)\otimes 1_T\in\mathcal I\mathcal J.$ Hence $\mathcal I\mathcal J$ is a tensor ideal.
\ \hfill $\Box$
\vskip 10pt

\begin{Th}\label{2}
Let $(\mathcal C,\otimes,\mathbbm{1})$ be a closed tensor extriangulated category in which any object is strongly dualisable. If $\mathcal I$ is a tensor ideal of $\mathcal C$, then both $\mathcal I^{\perp_{\mathbb E}}\,\,\text{and}\,\,{}^{\perp_{\mathbb E}}\mathcal I$ are tensor ideals of $\mathcal C$.
\end{Th}

\Pf.
We only prove $\mathcal I^{\perp_{\mathbb E}}$ is a tensor ideal of $\mathcal C$, ${}^{\perp_{\mathbb E}}\mathcal I$ is dual to $\mathcal I^{\perp_{\mathbb E}}$.

Let $j:X\longrightarrow Y\in\mathcal I^{\perp_{\mathbb E}}$ and $T\in\mathcal C$ is strongly dualisable. For any morphism $i:A\longrightarrow B\in\mathcal I,$ we obtain the following commutative diagram:
$$
\xymatrix@C=5em@R=3em{
\mathbb{E}(B\otimes T,X)\ar[r]^{\mathbb{E}(i\otimes 1_T,j)}\ar[d]_{\cong}&\mathbb{E}(A\otimes T,Y)\ar[d]^{\cong}\\
\mathbb{E}\bigl(B,\operatorname{hom}(T,X)\bigr)\ar[r]^{\mathbb{E}(i,\operatorname{hom}(T,j))}\ar[d]_{\cong}&\mathbb{E}\bigl(A,\operatorname{hom}(T,Y)\bigr)\ar[d]^{\cong}\\
\mathbb{E}(B,T^{\vee}\otimes X)\ar[r]_{\mathbb{E}(i,1_{T^{\vee}}\otimes j)}&\mathbb{E}(A,T^{\vee}\otimes Y)
}
$$
The isomorphisms in the upper square follow from the fact that the adjoint pair is extriangulated, while those in the lower square follow from the assumption that $T\in\mathcal C$ is strongly dualisable. Since $\mathcal I$ is a tensor ideal, $i\otimes1_{T}\in\mathcal I.$ Moreover, since $j\in\mathcal I^{\perp_{\mathbb E}}$, we have $\mathbb E(i\otimes1_{T},j)=0.$ Hence, $\mathbb{E}(i,1_{T^{\vee}}\otimes j)=\mathbb{E}(i\otimes 1_T,j)=0$. It follows that $1_{T^{\vee}}\otimes j\in\mathcal I^{\perp_{\mathbb E}}.$ Thus $\mathcal I^{\perp_{\mathbb E}}$ is a tensor ideal of $\mathcal C$ by Lemma \ref{L3}.
\ \hfill $\Box$
\vskip 10pt

Recall that a morphism $e:E\rightarrow E'$ is injective \cite{XFGS} if for any $\mathbb E$-triangle
$$
\xymatrix{
E \ar[r]^{f}& X \ar[r]^{i}& C \ar@{-->}[r]^{\delta}& {}
}
$$
$e$ factors through $f$. The notion of a projective morphism is defined dually. One may check easily that the class of injective morphisms is an ideal. We let $\mathbb E\text{-inj}$ denote the ideal of injective morphisms. Note that the ideal $\operatorname{Hom}$ consists of all morphisms in $\mathcal C$, hence a morphism $e:E\rightarrow E'$ is injective if and only if it belongs to the right orthogonal ideal $\operatorname{Hom}^{\perp_{\mathbb E}}$ of $\operatorname{Hom}$, and so $\mathbb E\text{-inj}=\operatorname{Hom}^{\perp_{\mathbb E}}.$
\begin{Cor}
Let $(\mathcal C,\otimes,\mathbbm{1})$ be a closed tensor extriangulated category in which any object is strongly dualisable. Then $\mathbb E\text{-inj}$ and $\mathbb E\text{-proj}$ are tensor ideals of
$\mathcal C$.
\end{Cor}

\Pf.
Since $\mathbb E\text{-inj}=\operatorname{Hom}^{\perp_{\mathbb E}},\,\,\mathbb E\text{-proj}={}^{\perp_{\mathbb E}}\operatorname{Hom},$ and $\operatorname{Hom}$ is clearly a tensor ideal,
the conclusion follows immediately from Theorem \ref{2}.
\ \hfill $\Box$
\vskip 10pt

Recall that in a monoidal category $(\mathcal C,\otimes,\mathbbm1)$, the pentagon axiom asserts that, for any $A,B,C,D\in\mathcal C$, $\alpha_{A\otimes B,C,D}\alpha_{A,B,C\otimes D}=(\alpha_{A,B,C}\otimes1_D)\alpha_{A,B\otimes C,D}(1_A\otimes\alpha_{B,C,D}).$ The naturality of the associativity constraint means that, for any morphisms $f:A\to A'$, $g:B\to B'$ and $h:C\to C'$, $\alpha_{A',B',C'}(f\otimes(g\otimes h))=((f\otimes g)\otimes h)\alpha_{A,B,C}.$
The triangle axiom states that, for any $A,B\in\mathcal C$, $1_A\otimes\lambda_B=(\rho_A\otimes1_B)\alpha_{A,\mathbbm1,B}.$ Moreover, the coherence axioms imply the compatibility relations $(\lambda_A\otimes1_B)\alpha_{\mathbbm1,A,B}=\lambda_{A\otimes B},\,\,\rho_{A\otimes B}\alpha_{A,B,\mathbbm1}=1_A\otimes\rho_B,$ together with $\lambda_{\mathbbm1}=\rho_{\mathbbm1}$. The unit constraints are also natural. For any morphism $f:A\to B$, we have $\lambda_B(1_{\mathbbm1}\otimes f)=f\lambda_A$ and $\rho_B(f\otimes1_{\mathbbm1})=f\rho_A$. For more details, refer to \cite{L}.

\begin{Pro}\label{P1}
Let $(\mathcal C,\otimes,\mathbbm{1})$ be a closed tensor extriangulated category, and let $T\in\mathcal C$ be strongly dualisable. Then there exist morphisms $\operatorname{ev}_T:T\otimes T^\vee\longrightarrow\mathbbm{1}$ and
$\operatorname{coev}_T:\mathbbm{1}\longrightarrow T^\vee\otimes T$
such that
$$\lambda_T(\operatorname{ev}_T\otimes1_T)\alpha_{T,T^\vee,T}(1_T\otimes\operatorname{coev}_T)\rho_T^{-1}=1_T,$$
$$\rho_{T^\vee}(1_{T^\vee}\otimes\operatorname{ev}_T)\alpha_{T^\vee,T,T^\vee}^{-1}(\operatorname{coev}_T\otimes1_{T^\vee})\lambda_{T^\vee}^{-1}=1_{T^\vee}.$$
\end{Pro}

\Pf.
Since $\mathcal C$ is closed, there is a natural isomorphism
$$
\mathcal A_{X,Y}:\operatorname{Hom}(T\otimes X,Y)\xrightarrow{\cong}\operatorname{Hom}(X,\operatorname{hom}(T,Y))
$$
for any $X,Y\in\mathcal C$. Let $\psi_Y:T\otimes\operatorname{hom}(T,Y)\longrightarrow Y$ be the counit of the adjunction $T\otimes-\dashv\operatorname{hom}(T,-)$. By the definition of the counit, we have
$\mathcal A_{\operatorname{hom}(T,Y),Y}(\psi_Y)=1_{\operatorname{hom}(T,Y)}$. For any morphism $f:X\longrightarrow\operatorname{hom}(T,Y)$, consider the following commutative diagram:
$$
\xymatrix{
T\otimes X\ar[rr]^{1_T\otimes f}\ar[d]_{\psi_Y(1_T\otimes f)}&&T\otimes\operatorname{hom}(T,Y)\ar[d]^{\psi_Y}\\
Y\ar@{=}[rr]&&Y.
}
$$
By \cite[Proposition 12.8.1(vii)]{Z}, the preceding diagram yields the following commutative diagram:
$$
\xymatrix{
X\ar[rr]^{f}\ar[d]_{\mathcal A_{X,Y}(\psi_Y(1_T\otimes f))}&&\operatorname{hom}(T,Y)\ar[d]^{\mathcal A_{\operatorname{hom}(T,Y),Y}(\psi_Y)}\\
\operatorname{hom}(T,Y)\ar@{=}[rr]_{1_{\operatorname{hom}(T,Y)}}&&\operatorname{hom}(T,Y).
}
$$
Consequently, $\mathcal A_{X,Y}(\psi_Y(1_T\otimes f))=\mathcal A_{\operatorname{hom}(T,Y),Y}(\psi_Y)f=1_{\operatorname{hom}(T,Y)}f=f$. Since $\mathcal A_{X,Y}$ is bijective, we obtain $\mathcal A^{-1}_{X,Y}(f)=\psi_Y(1_T\otimes f)$.
Taking $X=T^\vee$ and $Y=\mathbbm{1}$, the identity $1_{T^\vee}$ corresponds uniquely to a morphism $\operatorname{ev}_T:T\otimes T^\vee\longrightarrow\mathbbm{1}$ under the adjunction isomorphism $\mathcal A_{T^\vee,\mathbbm{1}}$, that is,
$\mathcal A_{T^\vee,\mathbbm{1}}(\operatorname{ev}_T)=1_{T^\vee}$. For any $Y\in\mathcal C$, consider the composition
$$
T\otimes(T^\vee\otimes Y)\xrightarrow{\alpha_{T,T^\vee,Y}}(T\otimes T^\vee)\otimes Y\xrightarrow{\operatorname{ev}_T\otimes1_Y}\mathbbm{1}\otimes Y\xrightarrow{\lambda_Y}Y.
$$
By the standard construction of the canonical morphism $\phi_Y:T^\vee\otimes Y\longrightarrow\operatorname{hom}(T,Y)$, the morphism $\phi_Y$ is the adjoint transpose of the preceding composite under $\mathcal A_{T^\vee\otimes Y,Y}$. Set
$\phi_Y=\mathcal A_{T^\vee\otimes Y,Y}\left(\lambda_Y(\operatorname{ev}_T\otimes1_Y)\alpha_{T,T^\vee,Y}\right).$ Hence, we have
$$
\psi_Y(1_T\otimes\phi_Y)=\mathcal A^{-1}_{T^\vee\otimes Y,Y}(\phi_Y)=\mathcal A^{-1}_{T^\vee\otimes Y,Y}\mathcal A_{T^\vee\otimes Y,Y} \left(\lambda_Y(\operatorname{ev}_T\otimes1_Y)\alpha_{T,T^\vee,Y}\right)=\lambda_Y(\operatorname{ev}_T\otimes1_Y)\alpha_{T,T^\vee,Y},
$$
and then the following diagram commutes:
$$
\xymatrix{
T\otimes(T^\vee\otimes Y)\ar[rr]^{1_T\otimes\phi_Y}\ar[d]_{\alpha_{T,T^\vee,Y}}&&T\otimes\operatorname{hom}(T,Y)\ar[dd]^{\psi_Y}\\
(T\otimes T^\vee)\otimes Y\ar[d]_{\operatorname{ev}_T\otimes1_Y}&&\\\mathbbm{1}\otimes Y\ar[rr]_{\lambda_Y}&&Y.
}
$$
Since $T$ is strongly dualisable, $\phi_Y$ is an isomorphism for any $Y\in\mathcal C$.
Hence the inverse of the adjunction isomorphism $\mathcal A_{X,Y}$ and the canonical isomorphism $\phi_Y$ induce a natural isomorphism
$$
\Phi_{X,Y}:\operatorname{Hom}(X,T^\vee\otimes Y)\xrightarrow{\cong}\operatorname{Hom}(T\otimes X,Y),
$$
i.e., obtain from morphism composition $\operatorname{Hom}(X,T^\vee\otimes Y)\xrightarrow{(\phi_Y)_*}\operatorname{Hom}(X,\operatorname{hom}(T,Y))\xrightarrow{\mathcal A^{-1}_{X,Y}}\operatorname{Hom}(T\otimes X,Y),$
where $(\phi_Y)_*=\operatorname{Hom}(X,\phi_Y)$. Thus $\Phi_{X,Y}(g)=\mathcal A^{-1}_{X,Y}(\phi_Yg)$ for any $g\in\operatorname{Hom}(X,T^\vee\otimes Y)$. By the functoriality of the tensor product, we obtain
$$
\Phi_{X,Y}(g)=\mathcal A^{-1}_{X,Y}(\phi_Yg)=\psi_Y(1_T\otimes(\phi_Yg))=\psi_Y(1_T\otimes\phi_Y)(1_T\otimes g)=\lambda_Y(\operatorname{ev}_T\otimes1_Y)\alpha_{T,T^\vee,Y}(1_T\otimes g).
$$
In particular, since $\Phi_{\mathbbm1,T}$ is bijective, there exists a unique morphism $\operatorname{coev}_T:\mathbbm1\longrightarrow T^\vee\otimes T$ such that $\Phi_{\mathbbm1,T}(\operatorname{coev}_T)=\rho_T$.
Consequently, $\lambda_T(\operatorname{ev}_T\otimes1_T)\alpha_{T,T^\vee,T}(1_T\otimes\operatorname{coev}_T)=\rho_T,$ which yields $\lambda_T(\operatorname{ev}_T\otimes1_T)\alpha_{T,T^\vee,T}(1_T\otimes\operatorname{coev}_T)\rho_T^{-1}=1_T.$

It remains to prove the second identity. Since $\Phi_{X,Y}(g)=\lambda_Y(\operatorname{ev}_T\otimes1_Y)\alpha_{T,T^\vee,Y}(1_T\otimes g),$ taking $X=T^\vee$, $Y=T\otimes T^\vee$, and $g=\alpha^{-1}_{T^\vee,T,T^\vee}(\operatorname{coev}_T\otimes1_{T^\vee})\lambda_{T^\vee}^{-1},$ we obtain
$$
\begin{aligned}
\Phi_{T^\vee,T\otimes T^\vee}\left(\alpha^{-1}_{T^\vee,T,T^\vee}(\operatorname{coev}_T\otimes1_{T^\vee})\lambda_{T^\vee}^{-1}\right)&=\lambda_{T\otimes T^\vee}(\operatorname{ev}_T\otimes1_{T\otimes T^\vee})\alpha_{T,T^\vee,T\otimes T^\vee}\\
&\qquad\circ(1_T\otimes\alpha^{-1}_{T^\vee,T,T^\vee})(1_T\otimes(\operatorname{coev}_T\otimes1_{T^\vee}))(1_T\otimes\lambda_{T^\vee}^{-1})\\
&=\left(\left[\lambda_T(\operatorname{ev}_T\otimes1_T)\alpha_{T,T^\vee,T}(1_T\otimes\operatorname{coev}_T)\right]\otimes1_{T^\vee}\right)\\
&\qquad\circ\alpha_{T,\mathbbm1,T^\vee}(1_T\otimes\lambda_{T^\vee}^{-1})\\
&=(\rho_T\otimes1_{T^\vee})\alpha_{T,\mathbbm1,T^\vee}(1_T\otimes\lambda_{T^\vee}^{-1})\\
&=(1_T\otimes\lambda_{T^\vee})(1_T\otimes\lambda_{T^\vee}^{-1})\\
&=1_{T\otimes T^\vee}.
\end{aligned}
$$
Here the second equality follows from the pentagon axiom, the naturality of the associativity constraint, and the compatibility of the left unit constraint; the third equality follows from the first triangle identity; and the fourth follows from the triangle axiom for the monoidal constraints. By the naturality of $\Phi_{X,Y}$ in $Y$, we have the following commutative diagram:
$$
\xymatrix@C=5em@R=4em{
\operatorname{Hom}(T^\vee,T^\vee\otimes(T\otimes T^\vee))\ar[r]^-{\Phi_{T^\vee,T\otimes T^\vee}}\ar[d]_{(1_{T^\vee}\otimes\operatorname{ev}_T)_*}&\operatorname{Hom}(T\otimes T^\vee,T\otimes T^\vee)\ar[d]^{(\operatorname{ev}_T)_*}\\
\operatorname{Hom}(T^\vee,T^\vee\otimes\mathbbm1)\ar[r]^-{\Phi_{T^\vee,\mathbbm1}}&\operatorname{Hom}(T\otimes T^\vee,\mathbbm1),
}
$$
where $(1_{T^\vee}\otimes\operatorname{ev}_T)_*=\operatorname{Hom}(T^\vee,1_{T^\vee}\otimes\operatorname{ev}_T)$ and $(\operatorname{ev}_T)_*=\operatorname{Hom}(T\otimes T^\vee,\operatorname{ev}_T)$. Then, by the preceding equality we obtain
$$
\Phi_{T^\vee,\mathbbm1}\left((1_{T^\vee}\otimes\operatorname{ev}_T)\alpha^{-1}_{T^\vee,T,T^\vee}(\operatorname{coev}_T\otimes1_{T^\vee})\lambda_{T^\vee}^{-1}\right)=\operatorname{ev}_T\,\Phi_{T^\vee,T\otimes T^\vee}\left( \alpha^{-1}_{T^\vee,T,T^\vee}(\operatorname{coev}_T\otimes1_{T^\vee})\lambda_{T^\vee}^{-1}\right)=\operatorname{ev}_T.
$$
On the other hand, by the definition of $\Phi_{X,Y}$, the triangle axiom, and the naturality of the right unit constraint, we obtain
$$
\Phi_{T^\vee,\mathbbm1}(\rho_{T^\vee}^{-1})=\lambda_{\mathbbm1}(\operatorname{ev}_T\otimes1_{\mathbbm1})\alpha_{T,T^\vee,\mathbbm1}(1_T\otimes\rho_{T^\vee}^{-1})=\lambda_{\mathbbm1}(\operatorname{ev}_T\otimes1_{\mathbbm1})
\rho_{T\otimes T^\vee}^{-1}=\lambda_{\mathbbm1}\rho_{\mathbbm1}^{-1}\operatorname{ev}_T=\operatorname{ev}_T,
$$
where the last equality follows from $\lambda_{\mathbbm1}=\rho_{\mathbbm1}$. Since $\Phi_{T^\vee,\mathbbm1}$ is injective, the preceding equalities imply $(1_{T^\vee}\otimes\operatorname{ev}_T)\alpha^{-1}_{T^\vee,T,T^\vee}(\operatorname{coev}_T\otimes1_{T^\vee})\lambda_{T^\vee}^{-1}=\rho_{T^\vee}^{-1},$ which yields $\rho_{T^\vee}(1_{T^\vee}\otimes\operatorname{ev}_T)\alpha^{-1}_{T^\vee,T,T^\vee}(\operatorname{coev}_T\otimes1_{T^\vee})\\\lambda_{T^\vee}^{-1}=1_{T^\vee}.$
\ \hfill $\Box$
\vskip 10pt

From the above argument, we obtain the main result of this section as follows.

\begin{Th}\label{3}
Let $(\mathcal C,\otimes,\mathbbm{1})$ be a closed tensor extriangulated category in which every object is strongly dualisable, and let $\mathcal I$ be a tensor ideal of $\mathcal C$. Then the following statements hold:

$(1)$ If $i:I\longrightarrow A$ is an $\mathcal I$-precover of $A$, then for any $T\in\mathcal C$, $i\otimes1_T:I\otimes T\longrightarrow A\otimes T$ is an $\mathcal I$-precover of $A\otimes T$;

$(2)$ If $i:I\longrightarrow A$ is a special $\mathcal I$-precover of $A$, then for any $T\in\mathcal C$, $i\otimes1_T:I\otimes T\longrightarrow A\otimes T$ is a special $\mathcal I$-precover of $A\otimes T$.
\end{Th}

\Pf.
$(1)$ Since $\mathcal I$ is a tensor ideal, we have $i\otimes1_T:I\otimes T\longrightarrow A\otimes T$ in $\mathcal I$. Let $f:X\longrightarrow A\otimes T$ be any morphism in $\mathcal I$. Since $T\in\mathcal C$ is strongly dualisable, there is a natural isomorphism
$$
\Psi_{X,A}:\operatorname{Hom}(X,A\otimes T)\xrightarrow{\cong}\operatorname{Hom}(X\otimes T^\vee,A).
$$
As in the proof of Proposition \ref{P1}, its inverse sends a morphism $h:X\otimes T^\vee\to A$ to $\Psi_{X,A}^{-1}(h)=(h\otimes1_T)\alpha_{X,T^\vee,T}(1_X\otimes\operatorname{coev}_T)\rho_X^{-1}.$ We now claim that, for any morphism $f:X\to A\otimes T$, we have $\Psi_{X,A}(f)=\rho_A(1_A\otimes\operatorname{ev}_T)\alpha^{-1}_{A,T,T^\vee}(f\otimes1_{T^\vee}).$ Indeed, by the definition of $\Psi_{X,A}^{-1}$, we have
\begin{align*}
\Psi_{X,A}^{-1}\bigl(\rho_A(1_A\otimes\operatorname{ev}_T)\alpha^{-1}_{A,T,T^\vee}(f\otimes1_{T^\vee})\bigr)&=\Bigl(\bigl[\rho_A(1_A\otimes\operatorname{ev}_T)\alpha^{-1}_{A,T,T^\vee}(f\otimes1_{T^\vee})\bigr]\otimes1_T\Bigr)\\
&\qquad\circ\alpha_{X,T^\vee,T}(1_X\otimes\operatorname{coev}_T)\rho_X^{-1}\\
&=(\rho_A\otimes1_T)((1_A\otimes\operatorname{ev}_T)\otimes1_T)(\alpha^{-1}_{A,T,T^\vee}\otimes1_T)\\
&\qquad\circ\alpha_{A\otimes T,T^\vee,T}(1_{A\otimes T}\otimes\operatorname{coev}_T)\rho_{A\otimes T}^{-1}f\\
&=(\rho_A\otimes1_T)((1_A\otimes\operatorname{ev}_T)\otimes1_T)\alpha_{A,T\otimes T^\vee,T}\\
&\qquad\circ(1_A\otimes\alpha_{T,T^\vee,T})\alpha^{-1}_{A,T,T^\vee\otimes T}(1_{A\otimes T}\otimes\operatorname{coev}_T)\rho_{A\otimes T}^{-1}f\\
&=(\rho_A\otimes1_T)\alpha_{A,\mathbbm1,T}(1_A\otimes(\operatorname{ev}_T\otimes1_T))\\
&\qquad\circ(1_A\otimes\alpha_{T,T^\vee,T})(1_A\otimes(1_T\otimes\operatorname{coev}_T))\alpha^{-1}_{A,T,\mathbbm1}\rho_{A\otimes T}^{-1}f\\
&=(1_A\otimes\lambda_T)(1_A\otimes(\operatorname{ev}_T\otimes1_T))(1_A\otimes\alpha_{T,T^\vee,T})\\
&\qquad\circ(1_A\otimes(1_T\otimes\operatorname{coev}_T))(1_A\otimes\rho_T^{-1})f\\
&=\Bigl(1_A\otimes\bigl[\lambda_T(\operatorname{ev}_T\otimes1_T)\alpha_{T,T^\vee,T}(1_T\otimes\operatorname{coev}_T)\rho_T^{-1}\bigr]\Bigr)f\\
&=(1_A\otimes1_T)f=f.
\end{align*}
Here the second equality follows from the naturality of the associativity and right unit constraints. The third equality follows from the pentagon axiom, and the fourth follows from the naturality of the associativity constraint. The fifth equality follows from the compatibility of the unit constraints, while the penultimate equality follows from the first triangle identity in Proposition \ref{P1}. On the other hand, since $\Psi_{X,A}^{-1}$ is the inverse of $\Psi_{X,A}$, we have
$\Psi_{X,A}^{-1}(\Psi_{X,A}(f))=f$. Since $\Psi_{X,A}^{-1}$ is injective, we conclude that $\Psi_{X,A}(f)=\rho_A(1_A\otimes\operatorname{ev}_T)\alpha^{-1}_{A,T,T^\vee}(f\otimes1_{T^\vee}).$

Let $f^*=\Psi_{X,A}(f)=\rho_A(1_A\otimes\operatorname{ev}_T)\alpha^{-1}_{A,T,T^\vee}(f\otimes1_{T^\vee})$. Since $f\otimes1_{T^\vee}\in\mathcal I$ and $\mathcal I$ is an ideal, we have $f^*\in\mathcal I$. Since $i:I\longrightarrow A$ is an $\mathcal I$-precover of $A$, there exists a morphism $h:X\otimes T^\vee\longrightarrow I$ such that $f^*=ih$.
$$
\xymatrix@C=4em@R=3em{
& X\otimes T^\vee\ar[d]^{f^\ast}\ar@{-->}[dl]_{\exists h}\\
I\ar[r]^{i}& A
}
$$
Now consider the natural isomorphism $\Psi_{X,I}:\operatorname{Hom}(X,I\otimes T)\xrightarrow{\cong}\operatorname{Hom}(X\otimes T^\vee,I)$. Set $\Psi_{X,I}(h')=h$, where $h'\in\operatorname{Hom}(X,I\otimes T)$. By the commutativity of the following diagram
$$
\xymatrix@C=6em@R=3em{
\operatorname{Hom}(X,I\otimes T)\ar[r]^-{\operatorname{Hom}(X,i\otimes1_T)}\ar[d]_{\Psi_{X,I}}^{\cong}&\operatorname{Hom}(X,A\otimes T)\ar[d]^{\Psi_{X,A}}_{\cong}\\
\operatorname{Hom}(X\otimes T^\vee,I)\ar[r]_-{\operatorname{Hom}(X\otimes T^\vee,i)}&\operatorname{Hom}(X\otimes T^\vee,A),
}
$$
we obtain $\Psi_{X,A}\operatorname{Hom}(X,i\otimes1_T)(h')=\operatorname{Hom}(X\otimes T^\vee,i)\Psi_{X,I}(h')=\operatorname{Hom}(X\otimes T^\vee,i)(h)=ih=f^*=\Psi_{X,A}(f).$ Since $\Psi_{X,A}$ is an isomorphism, it follows that
$f=(i\otimes1_T)h'$. Thus any morphism $f:X\longrightarrow A\otimes T$ in $\mathcal I$ factors through $i\otimes1_T$.
$$
\xymatrix@C=4em@R=3em{& X\ar[d]^{f}\ar@{-->}[dl]_{\exists h'} & \\
I\otimes T\ar[r]_{i\otimes1_T}& A\otimes T &
}
$$
Therefore $i\otimes1_T:I\otimes T\longrightarrow A\otimes T$ is an $\mathcal I$-precover of $A\otimes T$.

$(2)$ Let $i:I\longrightarrow A$ be a special $\mathcal I$-precover. There exists a commutative diagram of $\mathbb E$-triangles
$$
\xymatrix@C=3.8em@R=3em{
K\ar[r]^{x}\ar[d]_{j}&E\ar[r]^{y}\ar[d]_{u}&A\ar@{-->}[r]^{\delta}\ar@{=}[d]&{}\\
K'\ar[r]_{x'}&I\ar[r]_{i}&A\ar@{-->}[r]^{j_*\delta}&{}
}
$$
with $j\in\mathcal I^{\perp_{\mathbb E}}$. Let $T\in\mathcal C$. Applying $-\otimes T$ to the above diagram, we obtain the following commutative diagram:
$$
\xymatrix@C=3.8em@R=3em{
K\otimes T\ar[r]^{x\otimes1_T}\ar[d]_{j\otimes1_T}&E\otimes T\ar[r]^{y\otimes1_T}\ar[d]_{u\otimes1_T}&A\otimes T\ar@{-->}[r]^{\psi^T_{A,K}(\delta)}\ar@{=}[d]&{}\\
K'\otimes T\ar[r]_{x'\otimes1_T}&I\otimes T\ar[r]_{i\otimes1_T}&A\otimes T\ar@{-->}[r]^{\psi^T_{A,K'}(j_*\delta)}&{}.
}
$$
Hence we have $\psi^T_{A,K'}(j_*\delta)=(j\otimes1_T)_*\psi^T_{A,K}(\delta)$, i.e., the lower $\mathbb E$-triangle is obtained from a pushout along $j\otimes1_T$. Since $j\in\mathcal I^{\perp_{\mathbb E}}$, Theorem \ref{2} implies that
$j\otimes1_T\in\mathcal I^{\perp_{\mathbb E}}$. Moreover, $i\otimes1_T:I\otimes T\longrightarrow A\otimes T$ is an $\mathcal I$-precover by $(1)$. Therefore, $i\otimes1_T:I\otimes T\longrightarrow A\otimes T$ is a special $\mathcal I$-precover.
\ \hfill $\Box$
\vskip 10pt
\section{Complete tensor ideal cotorsion pairs}

The main goal of this section is to prove Salce's Lemma and Christensen's Lemma in a tensor extriangulated category, see Theorem \ref{T1} and Theorem \ref{7}.
Salce's Lemma plays a central role in approximation theory \cite{GT}; its ideal version in an exact category is given by \cite[Theorem 6.3]{FH},
while its ideal version in an extriangulated category is given by \cite[Theorem 3.5]{XFGS}.
Likewise, Christensen's Lemma in an exact category is given by \cite[Theorem 8.4]{FH},
and its counterpart in an extriangulated category is given by \cite[Theorem 4.3]{XFGS}.

In the rest of the paper, let $\mathcal{C}=(\mathcal C,\otimes,\mathbbm{1})$ be a tensor extriangulated category. We first recall the notion of an extension ideal of two ideals in $\mathcal{C}$.

\begin{Def}\text{\rm\cite[Definition 3.10]{XF}}
Let $i:A\to N$ and $j:M\to C$ be two morphisms in $\mathcal{C}$. A morphism $k:M\to N$ is said to be an \emph{extension of $j$ by $i$}, denoted by $k=i\star j$, if there is a commutative diagram
$$
\xymatrix@C=2.8em@R=2.8em{
& M \ar[d]_{s} \ar[dr]^{j} & \\
A \ar[r]^{m} \ar[dr]_{i}& B \ar[r]^{n} \ar[d]^{t}& C \ar@{-->}[r]^{\delta}& {} \\
& N & &
}
$$
where $k=ts$ and the horizontal sequence is an $\mathbb{E}$-triangle in $\mathcal{C}$. Let $\mathcal{I}$ and $\mathcal{J}$ be two ideals of $\mathcal{C}$. We define the \emph{extension ideal} of $\mathcal{J}$ by $\mathcal{I}$, denoted by $\mathcal{I}\diamond\mathcal{J}$, to be the ideal generated by the class of morphisms that arise as extensions $k=i\star j$, where $i\in\mathcal{I}$ and $j\in\mathcal{J}$. An ideal $\mathcal{I}$ is closed under extensions if $\mathcal{I}\diamond\mathcal{I}=\mathcal{I}$. Since $i\in i\star 0$ and $j\in 0\star j$ for any $i\in\mathcal I$ and $j\in\mathcal J$, respectively, it follows that $\mathcal I\cup\mathcal J\subseteq\mathcal I\diamond\mathcal J.$
\end{Def}

\begin{Lem}\label{6}
Let $\mathcal{C}$ be a tensor extriangulated category. If $\mathcal{I}$ and $\mathcal{J}$ are tensor ideals, then $\mathcal{I}\diamond\mathcal{J}$ is also a tensor ideal.
\end{Lem}

\Pf.
Let $f:A\longrightarrow B\in\mathcal I\diamond\mathcal J.$ Then there is a commutative diagram
$$
\xymatrix@C=3.5em@R=2.5em{
& A \ar[d]_{f_1} \ar[dr]^{i} & \\
J \ar[r]^{x} \ar[dr]_{j}& F \ar[r]^{y} \ar[d]_{f_2}& I \ar@{-->}[r]^{\delta}& {}\\
& B &
}
$$
with $f=f_2f_1,$ where $\delta$ is an $\mathbb E$-triangle, $i\in\mathcal I$ and $j\in\mathcal J$. For any $T\in\mathcal C$, applying the biextriangulated functor $-\otimes T$ to the above diagram, we obtain the following commutative diagram
$$
\xymatrix@C=3.5em@R=2.5em{
& A\otimes T\ar[d]_{f_1\otimes1_T}\ar[dr]^{i\otimes1_T}&\\
J\otimes T\ar[r]^{x\otimes1_T}\ar[dr]_{j\otimes1_T}&F\otimes T\ar[r]^{y\otimes1_T}\ar[d]_{f_2\otimes1_T}&I\otimes T\ar@{-->}[r]^{\psi^T_{I,J}(\delta)}&{}\\
&B\otimes T&
}
$$
in which $\psi^T_{I,J}(\delta)$ is an $\mathbb E$-triangle. Since $-\otimes T$ is a biextriangulated functor, $f\otimes1_T=(f_2f_1)\otimes1_T=(f_2\otimes1_T)(f_1\otimes1_T).$ Moreover, since $\mathcal I$ and $\mathcal J$ are tensor ideals, we have $i\otimes1_T\in\mathcal I\,\,\text{and}\,\,j\otimes1_T\in\mathcal J.$ Therefore, by the definition of $\mathcal I\diamond\mathcal J$, $f\otimes1_T\in\mathcal I\diamond\mathcal J.$ Thus $\mathcal I\diamond\mathcal J$ is a tensor ideal.
\ \hfill $\Box$
\vskip 10pt

\begin{Lem}\label{L1}
Let $(\mathcal C,\otimes,\mathbbm{1})$ be a closed tensor extriangulated category in which any object is strongly dualisable and $\mathcal I$, $\mathcal J$ are two tensor ideals of $\mathcal C$. Then, $\mathcal J^{\perp_{\mathbb E}}\diamond\mathcal I^{\perp_{\mathbb E}}\subseteq(\mathcal I\mathcal J)^{\perp_{\mathbb E}}.$
\end{Lem}

\Pf.
Let $c:C_0\longrightarrow C_1\in\mathcal J^{\perp_{\mathbb E}}\diamond\mathcal I^{\perp_{\mathbb E}}.$ Then $c=c_2c_1$, and there is a commutative diagram
$$
\xymatrix@C=3.2em@R=2.5em{
& C_0\ar[d]_{c_1}\ar[dr]^{f}&\\
J'\ar[r]^-m\ar[dr]_{g}&C\ar[r]^-e\ar[d]^{c_2}&I'\ar@{-->}[r]^-{\delta}&{}\\
&C_1&
}
$$
where $\delta$ is an $\mathbb E$-triangle, $f\in\mathcal I^{\perp_{\mathbb E}}\,\,\text{and}\,\,g\in\mathcal J^{\perp_{\mathbb E}}.$

For any $T\in\mathcal C$, applying the biextriangulated functor
$-\otimes T$ to the above diagram, we obtain the commutative diagram
$$
\xymatrix@C=3.5em@R=2.6em{
& C_0\otimes T\ar[d]_{c_1\otimes1_T}\ar[dr]^{f\otimes1_T}&\\
J'\otimes T\ar[r]^-{m\otimes1_T}\ar[dr]_{g\otimes1_T}&C\otimes T\ar[r]^-{e\otimes1_T}\ar[d]^{c_2\otimes1_T}&I'\otimes T\ar@{-->}[r]^-{\varphi^T_{I',J'}(\delta)}&{}\\
&C_1\otimes T&
}
$$
Since $\mathcal I$ and $\mathcal J$ are tensor ideals of $\mathcal C$, then $I^{\perp_{\mathbb E}}$ and $J^{\perp_{\mathbb E}}$ are tensor ideals of $\mathcal C$ by Theorem \ref{2}, and hence we have
$f\otimes1_T\in\mathcal I^{\perp_{\mathbb E}}$ and $g\otimes1_T\in\mathcal J^{\perp_{\mathbb E}}.$ Now let $i:I_0\longrightarrow I_1\in\mathcal I\,\,\text{and}\,\,j:J_0\longrightarrow I_0\in\mathcal J.$ Applying the transformation
$\mathbb{E}(ij,-)=\mathbb{E}(j,-)\mathbb{E}(i,-)$ to the above diagram, we obtain the following commutative diagram:
$$
\xymatrix@C=3.8em@R=2.8em{
&\mathbb E(I_1,C_0\otimes T)\ar[d]_{\mathbb E(i,c_1\otimes1_T)}\ar[dr]^{\mathbb E(i,f\otimes1_T)}&\\
\mathbb E(I_0,J'\otimes T)\ar[r]^-{\mathbb E(I_0,m\otimes1_T)}\ar[dr]_{\mathbb E(j,g\otimes1_T)}&\mathbb E(I_0,C\otimes T)\ar[r]^-{\mathbb E(I_0,e\otimes1_T)}\ar[d]^{\mathbb E(j,c_2\otimes1_T)}&\mathbb E(I_0,I'\otimes T)\\
&\mathbb E(J_0,C_1\otimes T)&
}
$$
in which the middle row is exact. Since $f\otimes 1_T\in \mathcal I^{\perp_{\mathbb E}}$ and $i\in\mathcal I$, we have $\mathbb E\bigl(i,f\otimes 1_T\bigr)=\mathbb E(I_0,e\otimes 1_T)\mathbb E(i,c_1\otimes 1_T)=0.$ It follows that $\operatorname{Im}\mathbb E(i,c_1\otimes 1_T)\subseteq\operatorname{Ker}\mathbb E(I_0,e\otimes 1_T).$ On the other hand, consider the exact sequence
$$
\mathbb E(I_0,J'\otimes T)\xrightarrow{\mathbb E(I_0,m\otimes 1_T)}\mathbb E(I_0,C\otimes T)\xrightarrow{\mathbb E(I_0,e\otimes 1_T)}\mathbb E(I_0,I'\otimes T),
$$
we obtain $\operatorname{Ker}\mathbb E(I_0,e\otimes 1_T)=\operatorname{Im}\mathbb E(I_0,m\otimes 1_T).$ Thus, $\operatorname{Im}\mathbb E(i,c_1\otimes 1_T)\subseteq\operatorname{Im}\mathbb E(I_0,m\otimes 1_T).$ Moreover, since $g\otimes 1_T\in \mathcal J^{\perp_{\mathbb E}}$ and $j\in\mathcal J$, we obtain $\mathbb E(j,g\otimes 1_T)=\mathbb E(j,c_2\otimes 1_T)\mathbb E(I_0,m\otimes 1_T)=0.$ Therefore, $\operatorname{Im}\mathbb E(I_0,m\otimes 1_T)\subseteq\operatorname{Ker}\mathbb E(j,c_2\otimes 1_T).$ Consequently, $\operatorname{Im}\mathbb E(i,c_1\otimes 1_T)\subseteq\operatorname{Ker}\mathbb E(j,c_2\otimes 1_T).$ It follows that
$$
\mathbb E(ij,c\otimes1_T)=\mathbb E(ij,(c_2\otimes1_T)(c_1\otimes1_T))=\mathbb E(j,c_2\otimes1_T)\mathbb E(i,c_1\otimes1_T)=0.
$$
Thus $c\otimes1_T\in(\mathcal I\mathcal J)^{\perp_{\mathbb E}}.$ Taking $T=\mathbbm 1$, we obtain $\mathcal J^{\perp_{\mathbb E}}\diamond\mathcal I^{\perp_{\mathbb E}}\subseteq(\mathcal I\mathcal J)^{\perp_{\mathbb E}}.$
\ \hfill $\Box$
\vskip 10pt

\begin{Def}
Let $(\mathcal C,\otimes,\mathbbm 1)$ be a tensor extriangulated category and let $\mathcal I$ be a tensor ideal of $\mathcal C$. A morphism $i:X\longrightarrow A$ is called a special tensor $\mathcal I$-precover of $A$ if for any $T\in\mathcal C$, the morphism $i\otimes 1_T:X\otimes T\longrightarrow A\otimes T$ is a special $\mathcal I$-precover of $A\otimes T$. Dually, a morphism
$j:A\longrightarrow Y$ is called a special tensor $\mathcal I$-preenvelope of $A$ if for any $T\in\mathcal C$, the morphism $j\otimes 1_T:A\otimes T\longrightarrow Y\otimes T$ is a special $\mathcal I$-preenvelope of $A\otimes T$.
\end{Def}

\begin{Rem}
By Theorem 2.15, in a closed tensor extriangulated category in which any object is strongly dualisable, a morphism is a special tensor \(\mathcal I\)-precover if and only if it is a special \(\mathcal I\)-precover. The dual statement holds for special preenvelopes. However, Definition 3.4 applies in an arbitrary tensor extriangulated category and emphasizes the compatibility of special ideal approximations with the tensor structure.
\end{Rem}

A tensor ideal $\mathcal I$ of $\mathcal C$ is called a special tensor precovering ideal if every object of $\mathcal C$ admits a special tensor $\mathcal I$-precover. The notions of a special tensor preenveloping ideal are defined dually.

A pair $(\mathcal I,\mathcal J)$ of ideals of $\mathcal C$ is called a tensor ideal cotorsion pair if $\mathcal I={}^{\perp_{\mathbb E}}\mathcal J\,\,\text{and}\,\,\mathcal J=\mathcal I^{\perp_{\mathbb E}},$
and both $\mathcal I$ and $\mathcal J$ are tensor ideals. A tensor ideal cotorsion pair $(\mathcal I,\mathcal J)$ is called complete if $\mathcal I$ is a special tensor precovering ideal and
$\mathcal J$ is special tensor preenveloping ideal.

Recall that the extriangulated category $\mathcal C$ has enough injective morphisms if for any $A\in\mathcal C$, there exists an $\mathbb E$-triangle $\xymatrix{A \ar[r]^{e}& E \ar[r]& N \ar@{-->}[r]^{\delta}& {}}$ with $e$ an injective morphism. That $\mathcal C$ has enough projective morphisms is defined dually. We denote by $\mathbb{E}\text{-inj}$ the ideal of injective morphisms.
Since $\operatorname{Hom}$ is the ideal of all morphisms in $\mathcal C$, a morphism $e:E\to E'$ is injective if and only if $e\in \operatorname{Hom}^{\perp_{\mathbb E}}.$ Hence
$\mathbb{E}\text{-inj}=\operatorname{Hom}^{\perp_{\mathbb E}}.$

\begin{Cor}\label{C1}
Let $(\mathcal C,\otimes,\mathbbm{1})$ be a closed tensor extriangulated category in which any object is strongly dualisable. If $\mathcal I$ is a tensor ideal of $\mathcal C$, then $\mathcal I^{\perp_{\mathbb E}}\diamond\mathbb E\text{-}\operatorname{inj}=\mathcal I^{\perp_{\mathbb E}}.$ In particular, $\mathcal I^{\perp_{\mathbb E}}\diamond\mathbb E\text{-}\operatorname{inj}$ is a tensor ideal of $\mathcal C$.
\end{Cor}

\Pf.
By Lemma \ref{L1}, $\mathcal I^{\perp_{\mathbb E}}\diamond\mathbb E\text{-}\operatorname{inj}=\mathcal I^{\perp_{\mathbb E}}\diamond\operatorname{Hom}^{\perp_{\mathbb E}}\subseteq(\operatorname{Hom}\mathcal I)^{\perp_{\mathbb E}}=\mathcal I^{\perp_{\mathbb E}}.$ Hence $\mathcal I^{\perp_{\mathbb E}}\diamond\mathbb E\text{-}\operatorname{inj}=\mathcal I^{\perp_{\mathbb E}}.$ Since $\mathcal I^{\perp_{\mathbb E}}$ is a tensor ideal, then $\mathcal I^{\perp_{\mathbb E}}\diamond\mathbb E\text{-}\operatorname{inj}$ is a tensor ideal of $\mathcal C$.
\ \hfill $\Box$
\vskip 10pt

Next, we give Salce's Lemma in an tensor extriangulated category as follows.

\begin{Th}\label{T1}
Let $(\mathcal C,\otimes,\mathbf 1)$ be a closed tensor extriangulated category in which every object is strongly dualisable. Assume that $\mathcal I$ and $\mathcal J$ are tensor ideals. Then the following statements hold:

$(1)$ If $\mathcal C$ has enough injective morphisms and $\mathcal I$ is a special tensor precovering ideal, then $\mathcal I^{\perp_{\mathbb E}}$ is a special tensor preenveloping ideal.

$(2)$ If $\mathcal C$ has enough projective morphisms and $\mathcal J$ is a special tensor preenveloping ideal, then ${}^{\perp_{\mathbb E}}\mathcal J$ is a special tensor precovering ideal.
\end{Th}

\Pf.
We only need to prove (1), and the proof of (2) is dual.

Let $A\in\mathcal C$. Since $\mathcal C$ has enough injective morphisms, there exists an $\mathbb E$-triangle
$$
\xymatrix{
A\ar[r]^-e&E\ar[r]&N\ar@{-->}[r]^-{\delta}&{}
}
$$
with $e\in\mathbb E\text{-}\operatorname{inj}.$ Since $\mathcal I$ is a special tensor precovering ideal, there is a pushout diagram of $\mathbb E$-triangles
$$
\xymatrix@C=3.6em@R=2.8em{
W_0\otimes T\ar[r]\ar[d]_{w\otimes1_T}&C_0\otimes T\ar[r]\ar[d]^{c\otimes1_T}&N\otimes T\ar@{-->}[r]^-{\psi^T_{N,W_0}(\delta')}\ar@{=}[d]&{}\\
W_1\otimes T\ar[r]&C_1\otimes T\ar[r]^-{i\otimes1_T}&N\otimes T\ar@{-->}[r]^-{\psi^T_{N,W_1}(w_*\delta')}&{}
}
$$
with $i\otimes1_T:C_1\otimes T\longrightarrow N\otimes T$ a special tensor $\mathcal I$-precover of $N\otimes T$ and $w\otimes1_T\in\mathcal I^{\perp_{\mathbb E}},$ where $T\in\mathcal C$ and
$\xymatrix{W_0\ar[r]&C_0\ar[r]&N\ar@{-->}[r]^-{\delta'}&{}}$ is an $\mathbb E$-triangle.

Applying the biextriangulated functor $-\otimes T$ to the $\mathbb E$-triangle $\xymatrix{A\ar[r]^-e&E\ar[r]&N\ar@{-->}[r]^-{\delta}&{}},$ we obtain the $\mathbb E$-triangle
$$
\xymatrix{
A\otimes T\ar[r]^-{e\otimes1_T}&E\otimes T\ar[r]&N\otimes T\ar@{-->}[r]^-{\psi^T_{N,A}(\delta)}&{}.
}
$$
Taking the homotopy pullback of $\psi^T_{N,A}(\delta)$ along $\psi^T_{N,W_1}(w_*\delta')$, followed by that of $(i\otimes1_T)^*\psi^T_{N,A}(\delta)$ along $c\otimes1_T:C_0\otimes T\longrightarrow C_1\otimes T,$ we obtain the following diagram, where all squares except the top one commute:
$$
\xymatrix@C=0.7em@R=2.7em{
{} & {} & {} & {} &W_0\otimes T\ar@{=}[rrrr]\ar@{-->}[dl]_{u\otimes1_T}\ar[dd]& {} & {} & {} &W_0\otimes T\ar[dl]^{w\otimes1_T}\ar[dd]\\
{} & {} & {} &W_1\otimes T\ar@{=}[rrrr]\ar[dd]^{\raisebox{2em}{\ensuremath{\scriptstyle k\otimes1_T}}}& {} & {} & {} &W_1\otimes T\ar[dd]& {}\\
{} &A\otimes T\ar[rrr]^-{j_0\otimes1_T\,\,\,\,\,\,\,\,\,\,\,\,\,\,\,}\ar@{=}[dl]\ar@{=}[dd]& {} & {} &B_0\otimes T\ar[rrrr]\ar[dl]^{b\otimes1_T}\ar[dd]& {} & {} & {} &C_0\otimes T\ar[dl]^{c\otimes1_T}\ar[dd]\\
A\otimes T\ar[rrr]^-{\,\,\,\,\,\,\,j_1\otimes1_T}\ar@{=}[dd]& {} & {} &B_1\otimes T\ar[rrrr]\ar[dd]& {} & {} & {} &C_1\otimes T\ar[dd]^{\raisebox{2em}{\ensuremath{\scriptstyle i\otimes1_T}}}& {}\\
{} &A\otimes T\ar[rrr]^-{e\otimes1_T\,\,\,\,\,\,}\ar@{=}[dl]& {} & {} &E\otimes T\ar[rrrr]\ar@{=}[dl]& {} & {} & {} &N\otimes T\ar@{=}[dl]\\
A\otimes T\ar[rrr]^-{e\otimes1_T}& {} & {} &E\otimes T\ar[rrrr]& {} & {} & {} &N\otimes T,& {}
}
$$
where $b\otimes1_T$ is obtained by \cite[Proposition~2.1]{XFGS} and $u\otimes1_T$ is obtained by $(\mathrm{ET3})^{\mathrm{op}}$ of \cite[Definition~2.12]{NP} from the following commutative diagram of E-triangles:
$$
\xymatrix@C=3.5em@R=2.6em{
W_0\otimes T\ar[r]\ar@{-->}[d]_{u\otimes1_T}&B_0\otimes T\ar[r]\ar[d]^{b\otimes1_T}&E\otimes T\ar@{-->}[r]\ar@{=}[d]&{}\\
W_1\otimes T\ar[r]^-{k\otimes1_T}&B_1\otimes T\ar[r]&E\otimes T\ar@{-->}[r]&{}.
}
$$
Consider the following commutative diagram of $\mathbb E$-triangles:
$$
\xymatrix@C=3.8em@R=2.7em{
A\otimes T\ar[r]^-{j_1\otimes1_T}\ar@{=}[d]&B_1\otimes T\ar[r]\ar[d]&C_1\otimes T\ar@{-->}[r]\ar[d]^{i\otimes1_T}&{}\\
A\otimes T\ar[r]^-{e\otimes1_T}&E\otimes T\ar[r]&N\otimes T\ar@{-->}[r]&{}.
}
$$
Since $i\otimes1_T\in\mathcal I\subseteq{}^{\perp_{\mathbb E}}(\mathcal I^{\perp_{\mathbb E}}),$ it suffices to prove that $j_1\otimes1_T\in\mathcal I^{\perp_{\mathbb E}}.$ Since the square
$$
\xymatrix@C=4em@R=2.7em{
W_0\otimes T\ar[r]\ar[d]_{w\otimes1_T}&C_0\otimes T\ar[d]^{c\otimes1_T}\\
W_1\otimes T\ar[r]&C_1\otimes T
}
$$
is homotopy cartesian, hence $u\otimes1_T$ factors through $w\otimes1_T\in\mathcal I^{\perp_{\mathbb E}}$ by \cite[Lemma~2.2]{XFGS}. Hence $u\otimes1_T\in\mathcal I^{\perp_{\mathbb E}}.$
Then we obtain the following commutative diagram:
$$
\xymatrix@C=3.8em@R=2.8em{
&A\otimes T\ar[d]_{j_0\otimes1_T}\ar[dr]^{e\otimes1_T}&\\
W_0\otimes T\ar[r]\ar[dr]_{(k\otimes1_T)(u\otimes1_T)}&B_0\otimes T\ar[r]\ar[d]^{b\otimes1_T}&E\otimes T\ar@{-->}[r]&{},\\
&B_1\otimes T&
}
$$
where the middle row is an $\mathbb E$-triangle. Hence
$$
j_1\otimes1_T=(b\otimes1_T)(j_0\otimes1_T)\in(k\otimes1_T)(u\otimes1_T)\star(e\otimes1_T)\subseteq\mathcal I^{\perp_{\mathbb E}}\diamond\mathbb E\text{-}\operatorname{inj}=\mathcal I^{\perp_{\mathbb E}},
$$
where the last equality follows from Corollary \ref{C1}. Therefore, $\mathcal I^{\perp_{\mathbb E}}$ is a special tensor preenveloping ideal.
\ \hfill $\Box$
\vskip 10pt

\begin{Cor}\label{C3}
Let $\mathcal C$ be a closed tensor extriangulated category in which every object is strongly dualisable. Then the following statements hold.

$(1)$ If $\mathcal C$ has enough injective morphisms and $\mathcal I$ is a special tensor precovering ideal, then $(\mathcal I,\mathcal I^{\perp_{\mathbb E}})$ is a complete tensor ideal cotorsion pair.

$(2)$ If $\mathcal C$ has enough projective morphisms and $\mathcal J$ is a special tensor preenveloping ideal, then $({}^{\perp_{\mathbb E}}\mathcal J,\mathcal J)$ is a complete tensor ideal cotorsion pair.
\end{Cor}

\Pf.
This follows immediately from Theorem \ref{T1}.
\ \hfill $\Box$
\vskip 10pt

Similarly, we can get the following lemma from \ref{T1}, which is similar to \cite[Lemma 3.6]{XFGS}.

\begin{Lem}\label{L2}
Let $(\mathcal C,\mathbb E,\mathfrak s,\otimes,\mathbbm 1)$ be a closed tensor extriangulated category in which every object is strongly dualisable, and $\mathcal I$ be a tensor ideal of $\mathcal C$. For any $T\in\mathcal C$, let
$$
\xymatrix@C=5.8em@R=2.8em{
A\otimes T\ar[r]^{a\otimes1_T}\ar@{=}[d]&Y\otimes T\ar[r]\ar[d]&I\otimes T\ar@{-->}[r]^{(i\otimes1_T)^*\psi^T_{X,A}(\delta)}\ar[d]^{i\otimes1_T}&{}\\
A\otimes T\ar[r]_{e\otimes1_T}&E\otimes T\ar[r]&X\otimes T\ar@{-->}[r]_{\psi^T_{X,A}(\delta)}&{}
}
$$
be a commutative diagram of $\mathbb E$-triangles, where $e\otimes1_T:A\otimes T\longrightarrow E\otimes T$ is an $\mathbb E$-injective morphism and $i\otimes1_T:I\otimes T\longrightarrow X\otimes T$ is a special $\mathcal I$-precover of $X\otimes T$. Then $a\otimes1_T:A\otimes T\longrightarrow Y\otimes T$ is a special $\mathcal I^{\perp_{\mathbb E}}$-preenvelope of
$A\otimes T$.
\end{Lem}

\begin{Th}\label{T2}
Let $(\mathcal C,\mathbb E,\mathfrak s,\otimes,\mathbbm 1)$ be a closed tensor extriangulated category in which every object is strongly dualisable. If $\mathcal I$ and $\mathcal J$ are special tensor precovering ideals of $\mathcal C$, then the product ideal $\mathcal I\mathcal J$ is a special tensor precovering ideal.
\end{Th}

\Pf.
Since $\mathcal I$ and $\mathcal J$ are tensor ideals, the product ideal $\mathcal I\mathcal J$ is also a tensor ideal. Let $A,T\in\mathcal C$. Since $\mathcal I$ is a special tensor precovering ideal, there is a homotopy pushout diagram of $\mathbb E$-triangles
$$
\xymatrix@C=3.2em@R=2.6em{
X'\otimes T\ar[r]\ar[d]_{u\otimes1_T}&I'\otimes T\ar[r]\ar[d]_{a\otimes1_T}&A\otimes T\ar@{-->}[r]\ar@{=}[d]&{}\\
X\otimes T\ar[r]&I\otimes T\ar[r]^-{i\otimes1_T}&A\otimes T\ar@{-->}[r]&{},
}
$$
where $i\otimes1_T:I\otimes T\longrightarrow A\otimes T$ is a special $\mathcal I$-precover and $u\otimes1_T\in\mathcal I^{\perp_{\mathbb E}}.$ Since $\mathcal J$ is a special tensor precovering ideal, there is also a homotopy pushout diagram of $\mathbb E$-triangles
$$
\xymatrix@C=3.2em@R=2.6em{
Y'\otimes T\ar[r]\ar[d]_{v\otimes1_T}&J'\otimes T\ar[r]\ar[d]&I\otimes T\ar@{-->}[r]^{\psi_{I,Y'}^T}\ar@{=}[d]&{}\\
Y\otimes T\ar[r]&J\otimes T\ar[r]^-{j\otimes1_T}&I\otimes T\ar@{-->}[r]&{},
}
$$
where $j\otimes1_T:J\otimes T\longrightarrow I\otimes T$ is a special $\mathcal J$-precover and $v\otimes1_T\in\mathcal J^{\perp_{\mathbb E}}.$ Hence, by the dual of \cite[Proposition 2.4]{XFGS}, we obtain the following diagram such that all squares except the top one commute:
$$
\xymatrix@C=1.2em@R=2.7em{
&Y'\otimes T\ar@{=}[rr]\ar@{-->}[dl]_{v'\otimes1_T}\ar[dd]^{\raisebox{2em}{\ensuremath{\scriptstyle m'\otimes1_T}}}&&Y'\otimes T\ar[dl]^{v\otimes1_T}\ar[dd]&&\\
Y\otimes T\ar@{=}[rr]\ar[dd]_{m\otimes1_T}&&Y\otimes T\ar[dd]&&&\\
&Z'\otimes T\ar[rr]\ar@{-->}[dl]_{t\otimes1_T}\ar[dd]^{\raisebox{2em}{\ensuremath{\scriptstyle n'\otimes1_T}}}&&J'\otimes T\ar[rr]\ar[dl]\ar[dd]&&A\otimes T\ar@{=}[dl]\ar@{=}[dd]\\
Z\otimes T\ar[rr]\ar[dd]_{n\otimes1_T}&&J\otimes T\ar[rr]\ar[dd]^{\raisebox{2em}{\ensuremath{\scriptstyle j\otimes1_T}}}&&A\otimes T\ar@{=}[dd]&\\
&X\otimes T\ar[rr]\ar@{=}[dl]&&I\otimes T\ar[rr]^-{i\otimes1_T\,\,\,\,\,\,\,\,\,\,\,\,\,\,\,}\ar@{=}[dl]&&A\otimes T\ar@{=}[dl]\\
X\otimes T\ar[rr]&&I\otimes T\ar[rr]^-{i\otimes1_T}&&A\otimes T.
}
$$
The morphism $t\otimes1_T:Z'\otimes T\longrightarrow Z\otimes T$ is obtained by \cite[Proposition 2.1]{XFGS}, since the square
$$
\xymatrix@C=4.5em@R=2.8em{
Z\otimes T\ar[r]\ar[d]&J\otimes T\ar[d]\\
X\otimes T\ar[r]&I\otimes T
}
$$
is homotopy cartesian by \cite[Proposition 2.4]{XFGS} and $\otimes$ is a biextriangulated functor. Moreover, by $(\mathrm{ET}3)^{\mathrm{op}}$, the morphism $v'\otimes1_T$ is obtained from the following commutative diagram of $\mathbb E$-triangles:
$$
\xymatrix@C=3.8em@R=2.8em{
Y'\otimes T\ar[r]\ar@{-->}[d]_{v'\otimes1_T}&Z'\otimes T\ar[r]\ar[d]^{t\otimes1_T}&X\otimes T\ar@{-->}[r]\ar@{=}[d]&{}\\
Y\otimes T\ar[r]&Z\otimes T\ar[r]&X\otimes T\ar@{-->}[r]&{}.
}
$$
since
$$
\xymatrix@C=3.4em@R=2.8em{
Y'\otimes T\ar[r]\ar[d]&J'\otimes T\ar[d]&\\
Y\otimes T\ar[r]&J\otimes T}
$$
is also homotopy cartesian, then $v'_T$ factors through $v\otimes1_T$ by \cite[Lemma~2.2]{XFGS}. Since $v\otimes1_T\in\mathcal J^{\perp_{\mathbb E}},$ we obtain $v'\otimes1_T\in\mathcal J^{\perp_{\mathbb E}}.$

Taking a homotopy pullback of $\psi_{I,Y'}^T$ along the morphism $a\otimes1_T:I'\otimes T\longrightarrow I\otimes T,$ and then applying the dual of \cite[Proposition~2.4]{XFGS} again, we obtain the
following commutative diagram:
$$
\xymatrix@C=1.2em@R=2.7em{
&Y'\otimes T\ar@{=}[rr]\ar[dd]^{\raisebox{2em}{\ensuremath{\scriptstyle m''\otimes1_T}}}&&Y'\otimes T\ar@{=}[dl]\ar[dd]&&\\
Y'\otimes T\ar@{=}[rr]\ar[dd]_{m'\otimes1_T}&&Y'\otimes T\ar[dd]&&&\\
&Z''\otimes T\ar[rr]\ar@{-->}[dl]_{s\otimes1_T}\ar[dd]^{\raisebox{2em}{\ensuremath{\scriptstyle n''\otimes1_T}}}&&J''\otimes T\ar[rr]\ar[dl]\ar[dd]&&A\otimes T\ar@{=}[dl]\ar@{=}[dd]\\
Z'\otimes T\ar[rr]\ar[dd]_{n'\otimes1_T}&&J'\otimes T\ar[rr]\ar[dd]&&A\otimes T\ar@{=}[dd]&\\
&X'\otimes T\ar[rr]\ar[dl]_{u\otimes1_T}&&I'\otimes T\ar[rr]\ar[dl]^{a\otimes1_T}&&A\otimes T\ar@{=}[dl]\\
X\otimes T\ar[rr]&&I\otimes T\ar[rr]^-{i\otimes1_T}&&A\otimes T.
}
$$
The morphism $s\otimes1_T:Z''\otimes T\longrightarrow Z'\otimes T$ is obtained by \cite[Proposition 2.1]{XFGS}, since the square
$$
\xymatrix@C=4.2em@R=2.8em{
Z'\otimes T\ar[r]\ar[d]&J'\otimes T\ar[d]\\
X\otimes T\ar[r]&I\otimes T
}
$$
is homotopy cartesian by \cite[Proposition 2.4]{XFGS} and $\otimes$ is a biextriangulated functor. Combining the above two three-dimensional diagrams, we obtain the following commutative diagram:
$$
\xymatrix@C=4.0em@R=2.8em{
&Z''\otimes T\ar[d]_{s\otimes1_T}\ar[dr]^{(u\otimes1_T)(n''\otimes1_T)}&\\
Y'\otimes T\ar[r]^{m'\otimes1_T}\ar[dr]_{(m\otimes1_T)(v'\otimes1_T)}&Z'\otimes T\ar[r]^{n'\otimes1_T}\ar[d]_{t\otimes1_T}&X\otimes T\ar@{-->}[r]&{}\\
&Z\otimes T.}
$$
It follows that
$$
(t\otimes1_T)(s\otimes1_T)\in((m\otimes1_T)(v'\otimes1_T))\star((u\otimes1_T)(n''\otimes1_T))\subseteq\mathcal J^{\perp_{\mathbb E}}\diamond\mathcal I^{\perp_{\mathbb E}}\subseteq(\mathcal I\mathcal J)^{\perp_{\mathbb E}}.
$$
Consequently, we obtain the following commutative diagram of $\mathbb E$-triangles:
$$
\xymatrix@C=4.0em@R=2.8em{
Z''\otimes T\ar[r]\ar[d]_{(t\otimes1_T)(s\otimes1_T)}&J''\otimes T\ar[r]\ar[d]&A\otimes T\ar@{-->}[r]\ar@{=}[d]&{}\\
Z\otimes T\ar[r]&J\otimes T\ar[r]^-{(ij)\otimes1_T}&A\otimes T\ar@{-->}[r]&{}.
}
$$
Since $(ij)\otimes1_T=(i\otimes1_T)(j\otimes1_T)\in\mathcal I\mathcal J$ and $(t\otimes1_T)(s\otimes1_T)\in(\mathcal I\mathcal J)^{\perp_{\mathbb E}},$ the morphism $(ij)\otimes1_T:J\otimes T\longrightarrow A\otimes T$ is a special $\mathcal I\mathcal J$-precover of $A\otimes T$. Therefore, $\mathcal I\mathcal J$ is a special tensor precovering ideal.
\ \hfill $\Box$
\vskip 10pt

\begin{Cor}\label{C2}
Let $(\mathcal C,\mathbb E,\mathfrak s,\otimes,\mathbbm 1)$ be a closed tensor extriangulated category in which every object is strongly dualisable. Assume that $\mathcal C$ has enough injective morphisms. If $\mathcal I$ and $\mathcal J$ are two special tensor precovering ideals of $\mathcal C$, then $(\mathcal I\mathcal J)^{\perp_{\mathbb E}}=\mathcal J^{\perp_{\mathbb E}}\diamond\mathcal I^{\perp_{\mathbb E}}.$
\end{Cor}

\Pf.
By Lemma \ref{L1}, it suffices to show that $(\mathcal I\mathcal J)^{\perp_{\mathbb E}}\subseteq\mathcal J^{\perp_{\mathbb E}}\diamond\mathcal I^{\perp_{\mathbb E}}.$ By Theorem \ref{T2}, $\mathcal I\mathcal J$ is a special tensor precovering ideal. Hence $(\mathcal I\mathcal J)^{\perp_{\mathbb E}}$ is a special tensor preenveloping ideal by Theorem \ref{T1}. Consequently, it is enough to show that, for every $A,T\in\mathcal C$, there exists a special tensor $(\mathcal I\mathcal J)^{\perp_{\mathbb E}}$-preenvelope $a\otimes1_T:A\otimes T\longrightarrow K\otimes T$
which belongs to $\mathcal J^{\perp_{\mathbb E}}\diamond\mathcal I^{\perp_{\mathbb E}}.$

Since $\mathcal C$ has enough injective morphisms, there exists an $\mathbb E$-triangle
$$
\xymatrix{
A\ar[r]^{e}&E\ar[r]&X\ar@{-->}[r]^{\delta}&{}
}
$$
with $e:A\to E$ an injective morphism. Applying the extriangulated functor $-\otimes T$, we obtain the $\mathbb E$-triangle
$$
\xymatrix{
A\otimes T\ar[r]^{e\otimes1_T}&E\otimes T\ar[r]&X\otimes T\ar@{-->}[r]^{\,\,\,\,\,\,\,\,\psi^T_{X,A}(\delta)}&{}
}
$$
Let $i\otimes1_T:I\otimes T\longrightarrow X\otimes T$ be a special tensor $\mathcal I$-precover. Taking a homotopy pullback of $\psi^T_{X,A}(\delta)$ along $i\otimes1_T$, we obtain the following
commutative diagram of $\mathbb E$-triangles:
$$
\xymatrix@C=3.8em@R=2.8em{
A\otimes T\ar[r]^-{b\otimes1_T}\ar@{=}[d]&L\otimes T\ar[r]\ar[d]&I\otimes T\ar@{-->}[r]\ar[d]^{i\otimes1_T}&{}\\
A\otimes T\ar[r]_-{e\otimes1_T}&E\otimes T\ar[r]&X\otimes T\ar@{-->}[r]&{}.
}
$$
By Lemma \ref{L2}, $b\otimes1_T\in\mathcal I^{\perp_{\mathbb E}}.$ For the object $I\otimes T$, we have the following homotopy pushout diagram of $\mathbb E$-triangles:
$$
\xymatrix@C=3.8em@R=2.8em{
Y\otimes T\ar[r]\ar[d]_{g\otimes1_T}&Z\otimes T\ar[r]^-{i_0\otimes1_T}\ar[d]_{c\otimes1_T}&I\otimes T\ar@{-->}[r]\ar@{=}[d]&{}\\
W\otimes T\ar[r]&J\otimes T\ar[r]_-{j\otimes1_T}&I\otimes T\ar@{-->}[r]&{},
}
$$
where $j\otimes1_T:J\otimes T\longrightarrow I\otimes T$ is a special $\mathcal J$-precover and $g\otimes1_T\in\mathcal J^{\perp_{\mathbb E}}.$ By the same argument as in the proof of Theorem \ref{T1}, we obtain the following three-dimensional diagram such that each square except the top one commutes:
$$
\xymatrix@C=1.2em@R=2.7em{
&&&Y\otimes T\ar[rr]\ar[dl]_{g'\otimes1_T}\ar[dd]&&Y\otimes T\ar[dl]^{g\otimes1_T}\ar[dd]\\
&&W\otimes T\ar@{=}[rr]\ar[dd]^{\raisebox{2em}{\ensuremath{\scriptstyle k\otimes1_T}}}&&W\otimes T\ar[dd]&\\
&A\otimes T\ar[rr]^{j_0\otimes1_T\,\,\,\,\,\,\,\,\,\,\,\,\,\,\,\,\,}\ar@{=}[dl]\ar@{=}[dd]&&B\otimes T\ar[rr]\ar[dl]_{l\otimes1_T}\ar[dd]&&Z\otimes T\ar[dl]^{c\otimes1_T}\ar[dd]^{i_0\otimes1_T}\\
A\otimes T\ar[rr]^{\,\,\,\,\,\,\,\,\,\,\,\,\,\,\,\,\,\,\,a\otimes1_T}\ar@{=}[dd]&&K\otimes T\ar[rr]\ar[dd]&&J\otimes T\ar[dd]^{\raisebox{2em}{\ensuremath{\scriptstyle j\otimes1_T}}}&\\
&A\otimes T\ar[rr]^{b\otimes1_T\,\,\,\,\,\,\,\,\,\,\,\,\,\,\,\,}\ar@{=}[dl]&&L\otimes T\ar[rr]\ar@{=}[dl]&&I\otimes T\ar@{=}[dl]\\
A\otimes T\ar[rr]^{b\otimes1_T}&&L\otimes T\ar[rr]&&I\otimes T&
}
$$
Since the corresponding square is homotopy cartesian, $g'\otimes1_T$ factors through $g\otimes1_T\in\mathcal J^{\perp_{\mathbb E}}$ by \cite[Definition~2.12]{NP}. Hence $g'\otimes1_T\in\mathcal J^{\perp_{\mathbb E}}.$ Therefore,
$$
a\otimes1_T=(l\otimes1_T)(j_0\otimes1_T)\in((k\otimes1_T)(g'\otimes1_T))\star(b\otimes1_T)\subseteq\mathcal J^{\perp_{\mathbb E}}\diamond\mathcal I^{\perp_{\mathbb E}}\subseteq(\mathcal I\mathcal J)^{\perp_{\mathbb E}}.
$$
By Theorem \ref{T2}, $(ij)\otimes1_T=(i\otimes1_T)(j\otimes1_T):J\otimes T\longrightarrow X\otimes T$ is a special tensor $\mathcal I\mathcal J$-precover. Moreover, we have the following commutative diagram of $\mathbb E$-triangles:
$$
\xymatrix@C=3.8em@R=2.8em{
A\otimes T\ar[r]^-{a\otimes1_T}\ar@{=}[d]&K\otimes T\ar[r]\ar[d]&J\otimes T\ar@{-->}[r]\ar[d]^{(ij)\otimes1_T}&{}\\
A\otimes T\ar[r]_-{e\otimes1_T}&E\otimes T\ar[r]&X\otimes T\ar@{-->}[r]&{}.
}
$$
Thus, by Lemma \ref{L2}, $a\otimes1_T:A\otimes T\longrightarrow K\otimes T$ is a special tensor $(\mathcal I\mathcal J)^{\perp_{\mathbb E}}$-preenvelope. Since $a\otimes1_T\in\mathcal J^{\perp_{\mathbb E}}\diamond\mathcal I^{\perp_{\mathbb E}},$ we obtain $(\mathcal I\mathcal J)^{\perp_{\mathbb E}}\subseteq\mathcal J^{\perp_{\mathbb E}}\diamond\mathcal I^{\perp_{\mathbb E}}.$
Therefore, $(\mathcal I\mathcal J)^{\perp_{\mathbb E}}=\mathcal J^{\perp_{\mathbb E}}\diamond\mathcal I^{\perp_{\mathbb E}}.$
\ \hfill $\Box$
\vskip 10pt

Next, we give Christensen's Lemma in an tensor extriangulated category as follows.

\begin{Th}\label{7}
Let $\mathcal C$ be a closed tensor extriangulated category in which any object is strongly dualisable and $\mathcal C$ has enough injective morphisms and enough projective morphisms. Let $P=(\mathcal I,\mathcal X),\,\,Q=(\mathcal J,\mathcal Y)$ be two complete tensor ideal cotorsion pairs. Then $(\mathcal I\mathcal J,\mathcal Y\diamond\mathcal X)$ and $(\mathcal I\diamond\mathcal J,\mathcal Y\mathcal X)$ are complete tensor ideal cotorsion pairs.
\end{Th}

\Pf.
Since $P=(\mathcal I,\mathcal X)\,\,\text{and}\,\,Q=(\mathcal J,\mathcal Y)$ are complete tensor ideal cotorsion pairs, we have $\mathcal X=\mathcal I^{\perp_{\mathbb E}}\,\,\text{and}\,\,\mathcal Y=\mathcal J^{\perp_{\mathbb E}}.$ Then both $\mathcal I$ and $\mathcal J$ are special tensor precovering ideals, both $\mathcal X$ and $\mathcal Y$ are special tensor preenveloping ideals.

We first consider the pair $(\mathcal I\mathcal J,\mathcal Y\diamond\mathcal X)$. By Corollary \ref{C2}, $(\mathcal I\mathcal J)^{\perp_{\mathbb E}}=\mathcal J^{\perp_{\mathbb E}}\diamond\mathcal I^{\perp_{\mathbb E}}=\mathcal{Y}\diamond\mathcal{X}.$ Hence, $(\mathcal I\mathcal J,\mathcal Y\diamond\mathcal X)=(\mathcal I\mathcal J,(\mathcal I\mathcal J)^{\perp_{\mathbb E}})$ is a tensor ideal cotorsion pair. Since $\mathcal I$ and $\mathcal J$ are special tensor precovering ideals, we obtain that $\mathcal IJ$ is a special tensor precovering ideal by Theorem \ref{T2}. Therefore, $(\mathcal I\mathcal J,\mathcal Y\diamond\mathcal X)$ is a complete tensor ideal cotorsion pair by Theorem \ref{T1}(1).

Next, we consider the pair $(\mathcal I\diamond\mathcal J,\mathcal Y\mathcal X)$. By the dual of Corollary \ref{C2}, $(\mathcal I\diamond\mathcal J)^{\perp_{\mathbb E}}=\mathcal J^{\perp_{\mathbb E}}\mathcal I^{\perp_{\mathbb E}}=\mathcal{YX}.$ Then, $(\mathcal I\diamond\mathcal J,\mathcal Y\mathcal X)=(\mathcal I\diamond\mathcal J,(\mathcal I\diamond\mathcal J)^{\perp_{\mathbb E}})$ is a tensor ideal cotorsion pair. Since both $\mathcal X$ and $\mathcal Y$ are special tensor preenveloping ideals, we have $\mathcal {YX}$ is a special tensor preenveloping ideal by the dual of Theorem \ref{T2}, and then $(\mathcal I\diamond\mathcal J,\mathcal Y\mathcal X)$ is a complete tensor ideal cotorsion pair by Theorem \ref{T1}(2).
\ \hfill $\Box$
\vskip 10pt

Let $\operatorname{CTCP}_{\otimes}(\mathcal C)$ denote the class of all complete tensor ideal cotorsion pairs in $\mathcal C$. For $P=(\mathcal I,\mathcal X),\,\,Q=(\mathcal J,\mathcal Y)$ in $\operatorname{CTCP}_{\otimes}(\mathcal C)$, define $P\odot Q:=(\mathcal I\mathcal J,\mathcal Y\diamond\mathcal X)$ and $P\circledast Q:=(\mathcal I\diamond\mathcal J,\mathcal Y\mathcal X).$ We immediately obtain the following result from Theorem \ref{7}.

\begin{Cor}
Let $\mathcal C$ be a closed tensor extriangulated category in which any object is strongly dualisable and $\mathcal C$ has enough injective morphisms and enough projective morphisms. Then $\operatorname{CTCP}_{\otimes}(\mathcal C)$ is closed under both operations $\odot$ and $\circledast$.
Moreover, applying these operations $\odot$ and $\circledast$ finitely many times, in any order, also yields a complete tensor ideal cotorsion pair.
\end{Cor}

\section{Declarations}
\textbf{Conflict of interest} This work does not have any conflicts of interest.

{\small

}

\end{document}